\documentclass[a4paper]{cas-sc}
\usepackage[english]{babel}

\usepackage{amsfonts,amsmath,amssymb,amsthm, amsopn}
\usepackage{graphicx}
\usepackage{algorithmic}
\usepackage{subcaption}

\usepackage[numbers]{natbib}
\usepackage{cleveref}

\usepackage{mathtools}
\usepackage{comment}
\usepackage{todonotes}

\usepackage{lipsum}
\DeclareGraphicsExtensions{.pdf,.png,.jpg}

\usepackage{enumitem}
\setlist[enumerate]{leftmargin=.5in}
\setlist[itemize]{leftmargin=.5in}

\newcommand{\BYDEF}{\mathrel{\overset{\makebox[0pt]{\textup{\tiny def}}}{=}}}

\def\e{\epsilon}
\def\g{\gamma}
\def\l{\lambda}
\def\ph{\varphi}

\newcommand{\norm}[1]{\|{#1}\|}
\newcommand{\cl}[1]{\mathcal{#1}}

\newcommand{\apply}[2]{\langle {#1}, {#2} \rangle}

\def\pop{c^*}

\newtheorem{theorem}{Theorem}[section]
\newtheorem{lemma}{Lemma}[section]
\newtheorem{proposition}{Proposition}[section]

\newtheorem{assumption}{Assumption}[section]
\crefname{assumption}{assumption}{assumptions}
\Crefname{assumption}{Assumption}{Assumptions}
\newtheorem{definition}{Definition}[section]

\newtheorem{remark}{Remark}[section]

\usepackage{xcolor}

\shorttitle{}    

\shortauthors{}

\begin{document}
\let\printorcid\relax
\let\WriteBookmarks\relax
\def\floatpagepagefraction{1}
\def\textpagefraction{.001}

\shorttitle{Weighted Moment-SoS approach to POMDPs}

\shortauthors{K. Avrachenkov et~al.}

\title [mode = title]{Weighted Moment-SoS approach to POMDPs with polynomial data: Duality and Convergence}
\author[1]{Konstantin Avrachenkov}
\ead{k.avrachenkov@inria.fr}

\affiliation[1]{organization={Team NEO, INRIA Sophia Antipolis},
                addressline={2004 Route des Lucioles}, 
                city={Valbonne},
                postcode={06902}, 
                country={France}}

\author[2]{Lucas Gamertsfelder}
\affiliation[2]{organization={Team AROMATH, INRIA Sophia Antipolis},
                addressline={2004 Route des Lucioles}, 
                city={Valbonne},
                postcode={06902}, 
                country={France}}
\ead{lucas.gamertsfelder@gmail.com}
\cormark[1]
\cortext[cor1]{Corresponding author}

\author[2]{Bernard Mourrain}
\ead{bernard.mourrain@inria.fr}

\begin{abstract}
We present a novel infinite-dimensional linear programming (IDLP) based method for solving Partially Observable Markov Decision Processes (POMDPs) with polynomial structure via Moment-SoS hierarchies. Standard belief-state IDLP formulations involve \textit{rational} belief-state dynamics arising from the Bayesian filter. In this work, we consider a reformulation of the POMDP over unnormalized beliefs, yielding polynomial system dynamics. This formulation, however, may break the contractivity of the Bellman operator and render the corresponding unweighted IDLP infeasible. Our key contribution is to restore contractivity by introducing an $\ell_1$-based Lyapunov weight and formulating the control problem in a weighted Banach space, yielding a well-posed IDLP with strong duality. This leads to a generalized moment problem (GMP) formulation, for which we establish convergence of the associated Moment-SoS hierarchy under appropriate assumptions, despite the lack of a uniform bound on the zeroth moment.

\end{abstract}


\maketitle 

\section{Introduction}\label{sec:intro}
Partially Observable Markov Decision Processes (POMDPs) provide a framework for decision-making under uncertainty, with numerous applications such as controlled sensing, machine learning, and economics. A well-established approach to continuous-state optimal control problems is to formulate these problems as infinite-dimensional linear programs (IDLPs) over occupational measures~\cite{finlay2008duality, gaitsgory2006linear, hernandez2002linear, bhatt1996occupation, borkar1988convex, buckdahn2011stochastic, kurtz1998existence}. 

Linear-programming-based optimal control problems can be approximated numerically in several ways. Grid-based discretization of the state-control space restricts the support of the occupational measure and can therefore yield upper bounds on the optimal value (see, e.g., \cite{gaitsgory2006linear, gaitsgory2009linear, gaitsgory2012approximate}). In contrast, grid-free Moment-SoS relaxations replace the infinite-dimensional nonnegativity constraints on occupational measures with finite-dimensional semidefinite conditions, enlarging the feasible set and therefore yielding lower bounds (see, e.g., \cite{henrion2014linear, korda2017convergence, henrion2020moment}).

While approximate dynamic programming \cite{shani2013survey, silver2010monte} and reinforcement learning \cite{hausknecht2015deep} methods provide effective approaches for solving POMDPs, they do not typically provide certificates of global optimality. Furthermore, classical POMDP solvers are primarily formulated for discrete state and action spaces \cite{shani2013survey}, and extensions to continuous-action domains often rely on sampling or other approximation techniques \cite{porta2006point}. In contrast, reformulating the POMDP in terms of occupational measures convexifies it into an infinite-dimensional linear program (IDLP), providing an exact characterization of the global optimal value while allowing continuous-action spaces. The resulting IDLP can be formulated as a Generalized Moment Problem (GMP), enabling grid-free Moment-SoS relaxations with convergent semidefinite approximations.

The size of Moment-SoS relaxations grows combinatorially with the number of variables and the relaxation order. Several approaches have been developed to reduce the computational burden, including RKHS representations \cite{berthier2022infinite, groudiev2025kernelsos, bach2024theory}, as well as structural reductions exploiting sparsity \cite{wang2023exploiting}, symmetry \cite{riener2013exploiting}, and inner approximations such as DSOS/SDSOS \cite{ahmadi2019dsos}. Convergence-rate analyses have also been performed in \cite{gamertsfelder2025effective, schlosser2024convergence, tacchi2022convergence}.

These recent scalability and convergence results motivate Moment-SoS as a method for obtaining convergent semidefinite approximations of the global optimal value of POMDPs with continuous state-control spaces. Polynomial optimization methods have been considered for the optimization of memoryless stochastic policies \cite{muller2021geometry}, and SoS techniques have been employed to certify properties of belief-state dynamics \cite{ahmadi2020control}. While Moment-SoS methods have found applications in discrete-time stochastic control (e.g., \cite{savorgnan2009discrete, saat2017analysis}), their extension to the optimal control problem over the belief space remains nontrivial owing to the rational-function nature of the Bayesian belief dynamics.


In this paper, we extend the Moment-SoS framework to POMDPs with polynomial data, where transition kernels, observation models, and stage costs depend polynomially on the control variables. For finite control spaces, such polynomial representations arise naturally (see \Cref{sec:tiger}), since the transition and observation matrices and the stage costs can be interpolated using polynomial bases.

To address the rational structure induced by the normalization in the Bayesian dynamics, we formulate the POMDP in terms of unnormalized beliefs, which yields strictly polynomial dynamics. Specifically, we consider the controlled recursion:
\begin{equation}
    y(t+1) = f(y(t), u(t), s(t+1))
    \quad y(0) \in Y \setminus \{0\},
\end{equation}
where
\begin{itemize}
    \item $y(t) \in Y \BYDEF \{y \in \mathbb{R}_+^{n+1} \mid \mathbf 1^Ty \le 1 \}$ is the unnormalized belief state,
    \item $u(t) \in \tilde{\cl U}(y(t))$ is the control input, taking values in compact control space $U$,
    \item $s(t+1) \in S$ is the observation, drawn from finite observation space $S$,
    \item $f(y,u,s) \BYDEF B_s(u) [P(u)]^T y$ is the unnormalized posterior belief, corresponding to the numerator of the classical Bayesian filter  with transition matrix $P(u)$ and observation matrix $B_s(u)$ (see, e.g., \cite{krishnamurthy2016partially}).
\end{itemize}
The objective is to minimize the expected discounted cost of the POMDP over all admissible control policies $\pi \in \Pi$:
\begin{equation}
    h_\e(b(0)) \BYDEF \min_{\pi \in \Pi} E \left[\sum_{t = 0}^\infty \e(1-\e)^t c(b(t), u(t)) \right] 
\end{equation}
{\color{black} where $1-\e\in(0,1)$ is the discount factor,} $b(t) \BYDEF y(t) / \|y(t)\|_1$ is the normalized belief
state whenever $y(t)\neq0$, and $c(b,u) = \bar{c}(u)^T b$, with $\bar{c}(u)$ the vector of real-valued costs associated with each hidden state 
(see \cite[Eq.~(7.25)]{krishnamurthy2016partially}). In the unnormalized domain, we define the polynomial stage cost $c(y,u) \BYDEF \bar{c}(u)^T y$, which satisfies $c(y,u) = \|y\|_1 c(b,u)$ for $y \neq 0$.

Working with unnormalized beliefs, however, breaks the contractivity of the associated Bellman operator in the standard sup-norm for certain values of the discount factor $\e$. To restore contractivity, we introduce an $\ell_1$-norm Lyapunov type weight $w(y) \BYDEF \|y\|_1$ (see, e.g., \cite[Notes on \S 7.3, Note 3, and Prop. 8.3.9]{hernandez2012further}). We then formulate the following infinite-dimensional linear program (IDLP):
\begin{equation}\label{eq:intro_weighted_idlp}
    \begin{aligned}
        c^*(\e, y(0)) = \inf_{\lambda \in C_{w,+}(G)^*} \quad & \apply{\lambda}{c} \\
        \text{s.t.} \quad & \apply{\lambda}{\ph(y) - (1-\e)\sum_{s \in S}\ph(f(y,u,s))} = \e \ph(y(0)), \quad \forall \ph \in C_w(Y).
    \end{aligned}
\end{equation}
Here, $C_w(Y)$ is the weighted Banach space of continuous test functions $\ph$ on $Y$ such that $\sup_{y\in Y\setminus\{0\}} 
|\ph(y)|/w(y) < \infty$, and $C_{w,+}(G)^*$ is the positive cone of linear functionals defined over the analogous weighted space on the state-control graph $G$. 

The first of our main results establishes an equivalence in value between the above IDLP and the POMDP.\\

\noindent{\textbf{Theorem A.}} (\Cref{prop:strong_duality} and \Cref{thm:main_idlp}) {\it\ {\color{black} Under the proposed weighted norm,} strong duality holds for the IDLP \eqref{eq:intro_weighted_idlp}, and its optimal value recovers the POMDP cost $h_\e(b(0))$ subject to a scaling:
$$
c^*(\e,y(0)) = \norm{y(0)}_1 h_\e(b(0)).
$$
}
\noindent The IDLP \eqref{eq:intro_weighted_idlp} is approached numerically by approximation in two stages: first, truncating the test functions $\ph$ to a finite basis of size $N$, thereby yielding a semi-infinite linear program (SILP) with optimum $c_N^*(\e,y(0))$. Second, relaxing the functional space via a degree-$\ell$ Moment-SoS hierarchy, {\color{black} yielding a semidefinite program with optimum $\pop_{N,\ell}(\e,y(0))$.} We establish the convergence of both approximation steps.

\noindent{\textbf{Theorem B}.} (\Cref{prop:N-approx-con} and \Cref{thm:mom_sos_convergence}) {\it\ Under reachability and Archimedean  conditions (\Cref{as:non_empty_reachability}, \Cref{as:archimedean}) on the state-control space, and assuming $G=Y\times U$, the two-level approximation converges to the optimal POMDP cost:
$$
\lim_{N \to \infty} \lim_{\ell \to \infty} \pop_{N,\ell} = \lim_{N \to \infty} c_N^* = \norm{y(0)}_1  h_\e(b(0)).
$$
}
\noindent Note that the first equality does not follow trivially from previously established Moment-SoS convergence results (see e.g., \cite{tacchi2022convergence, gamertsfelder2025effective}), since we do not have a uniform bound on the zeroth moment. Our final main result provides convergence of optimal trajectories generated by SILP-based feedback policies. \\
\noindent{\textbf{Theorem C}.} (\Cref{thm:feedback_silp}) {\it\  
Let $\psi^N$ be an optimal solution to the dual of the semi-infinite program $c^*_N(\e, y(0))$ and define
$$
u^N(y) \in \underset{u \in \tilde{\cl U}(y)}{\operatorname{argmin}} \Big\{ c(y,u) + (1-\e) \sum_{s \in S}\psi^N(f(y,u,s)) \Big\},\\
$$
$$
y^N(t+1) = f(y^N(t), u^N(y^N(t)), s(t+1)), \ \ y^N(0) = y(0),
$$
where $y^N(\cdot)$ and the optimal trajectory $y^*(\cdot)$ are generated along the same observation history $(s(t))_{t\geq 1}$ such that $w(y^*(t))>0$ for all $t\geq 0$. Under appropriate regularity conditions (see \Cref{as:non_empty_reachability} and \Cref{as:feedback_silp}), the state-control trajectories generated by $u^N$ converge pathwise to an optimal POMDP trajectory:
$$
\lim_{N \to \infty} u^N(y^N(t)) = u^*(t), \quad \text{and} \quad \lim_{N \to \infty} y^N(t) = y^*(t), \quad \forall t \ge 0.
$$
}
Theorem C provides a policy-extraction method at the SILP level. In practice, we use the dual polynomials from the finite-degree Moment-SoS SDP relaxations as computable proxies for $\psi^N$ to construct  approximate feedback policies. Establishing convergence guarantees for these finite-order Moment-SoS policies is left for future work.

We apply the proposed Moment-SoS framework to the classical two-armed bandit \cite{dynkin1979controlled} and tiger \cite{kaelbling1998planning} problems (\Cref{sec:examples}). {\color{black} For both problems, we compare the computed SDP values with those obtained via high-resolution value iteration and simulate the feedback policies derived from the SDP dual polynomials.}

{\color{black} A preliminary version of this work appeared in the Proceedings of the 2026 European Control Conference \cite{avrachenkov2026weighted}.} {\color{black} The conference version introduces the weighted IDLP formulation, establishes strong duality, and considers the two-armed bandit and tiger problems. The present manuscript proves convergence of the weighted Moment-SoS hierarchy despite the lack of a uniform bound on the zeroth moment, establishes dual attainment and strong duality for the SILP relaxation, provides complete proofs, and extends the numerical investigations.}

The paper is organized as follows. \Cref{sec:prelim} defines the standard POMDP and introduces the polynomial reformulation over unnormalized beliefs. \Cref{sec:idlp_form} develops the weighted IDLP framework and proves exactness (Theorem A). \Cref{sec:truncations} details the two-level $(N,\ell)$ relaxations, establishing the value and trajectory convergence guarantees (Theorems B and C). Finally, \Cref{sec:examples} {\color{black} illustrates the proposed framework via the two classical examples.}

\section{Preliminaries}\label{sec:prelim}
\subsection{Standard POMDP formulation}
We adopt the belief-state MDP formulation of POMDPs from \cite{krishnamurthy2016partially}. The system has a finite hidden state space $ X = \{0,1,\ldots,n\} $, a compact control space $ U \subset \mathbb{R}^{n_u}$, and a finite observation space $ S $. The belief state $ b \in \Delta_n \BYDEF \{ x \in \mathbb{R}_+^{n+1} \mid \sum_{i=0}^{n} x_i = 1 \} $ evolves under the Bayesian filter \cite{bertsekas1996stochastic,krishnamurthy2016partially}:
\begin{equation}\label{eq:pomdp_dyn}
\begin{split}
b(t+1) &= F(b(t), u(t), s(t+1)) \\ 
&= \frac{B_{s(t+1)}(u(t))[P(u(t))]^T b(t)}{\mathbf{1}^T B_{s(t+1)}(u(t))[P(u(t))]^T b(t)},
\end{split}
\end{equation}
where:

\setlist[itemize]{leftmargin=2.0em}
\begin{itemize}
\item $B_s(u) = \operatorname{diag}(B_{0s}(u),\ldots,B_{ns}(u))$, with $B_{is}(u) = P(s \mid x=i, u)$.
\item The numerator $B_s(u)[P(u)]^T b$ gives the unnormalized posterior belief, whose $i$-th component is
$$
\big(B_s(u)[P(u)]^T b\big)_i 
$$
$$
= P(s \mid x_{t+1}=i, u) \sum_{j=0}^n P(x_{t+1}=i \mid x_t=j, u) b_j.
$$
\item The denominator
$P(s\mid b,u)=\mathbf{1}^T B_s(u)[P(u)]^T b$
normalizes the posterior belief so that
$b(t+1)\in\Delta_n$ whenever $P(s\mid b,u)>0$.
If $P(s\mid b,u)=0$, we set $F(b,u,s)=b^\dagger$,
where $b^\dagger\in\Delta_n$ is an arbitrary fixed belief.
\item Controls $u(t)$, $t=0,1,\ldots$, are defined by a sequence of functions $\pi \BYDEF \{\pi_t(b),\ t=0,1,\ldots\}$ that are Borel-measurable selections of a set-valued map $\cl U(\cdot): \Delta_n \leadsto U$, such that
\begin{equation}\label{e-feedback-control}
u(t) = \pi_t(b(t)) \in \cl U(b(t)), \quad t=0,1,\ldots,
\end{equation}
where $\cl U(\cdot)$ is continuous and each $\cl U(b)$ is nonempty and compact for $b \in \Delta_n$.
\end{itemize}
Let $\Pi$ denote the set of all sequences of measurable selections of $\cl U(\cdot)$:
$$
\Pi \BYDEF \Big\{ \pi = \{\pi_t(\cdot),\ t=0,1,\ldots\} \ \big| \ \pi_t(b)\in \cl U(b),\ \forall\, b\in \Delta_n,\ 
\pi_t(\cdot)\ \text{Borel measurable} \Big\}.
$$
The objective is to minimize the expected discounted cost $$h_\e(b(0)) = \inf_{\pi \in \Pi} E\Big[\sum_{t=0}^\infty \e(1-\e)^t c(b(t), u(t))\Big],$$
where the expectation $E[\cdot ]$ is taken with respect to the probability measure induced by the policy $\pi$ and the initial belief $b(0)$ over the sequence of observations. The stage cost is $c(b,u) = \bar{c}(u)^T b$, with $\bar{c}(u)$ the vector of real-valued costs associated with each hidden state. To align with our polynomial framework, we assume that the entries of the transition matrix $P(u)$, the observation matrix $B_s(u)$, and the cost vector $\bar{c}(u)$ are polynomial functions of the control $u$. The optimal value function $V_\e(b)$ is the unique fixed point of the Bellman operator $\cl T(\cdot)$:
\begin{equation}\label{eq:bellman_normalized}
(\mathcal{T}q)(b) = \min_{u \in \cl U(b)} \{ c(b,u) + (1-\e)\sum_{s \in S} P(s|b,u) q(F(b,u,s)) \}.
\end{equation}
For any $q\in C(\Delta_n)$, the expression
$P(s\mid b,u)q(F(b,u,s))$ is continuous also at points
where $P(s\mid b,u)=0$, despite the potential
discontinuity of $F$, since
$$
|P(s\mid b,u)q(F(b,u,s))|
\leq \|q\|_\infty P(s\mid b,u).
$$
By Berge's maximum theorem and the contraction
of $\cl T$ in the sup-norm, we have $V_\e \in C(\Delta_n)$.

\begin{proposition}\label{prop:fixed_pt_closed_form}
    The fixed point $V_\e$ of \eqref{eq:bellman_normalized}
    satisfies
    \begin{equation}\label{eq:val_fixed_point}
        \e V_\e(b) = h_\e(b), \quad \forall b\in\Delta_n.
    \end{equation}
    Furthermore, there exists a stationary control plan
    $\pi^*$ that is optimal for every initial belief
    $b\in\Delta_n$.
\end{proposition}

\begin{proof}
The function $V_\e$ is bounded on the compact simplex
$\Delta_n$ and satisfies the Bellman equation
\eqref{eq:bellman_normalized}. For any control plan
$\pi\in\Pi$, we have
$$
V_\e(b(t)) \leq c(b(t),u(t))
+ (1-\e) E[V_\e(b(t+1))\mid b(t),u(t)].
$$
Multiplying by $\e(1-\e)^t$, taking the expectation,
and summing from $t=0$ to $T-1$, we obtain
$$
\e V_\e(b(0))-\e(1-\e)^T E[V_\e(b(T))]
\leq \e\sum_{t=0}^{T-1}(1-\e)^t E[c(b(t),u(t))].
$$
Since $V_\e$ and $c$ are bounded and $1-\e\in(0,1)$,
letting $T\to\infty$ yields
$$
\e V_\e(b(0))\leq
E\left[\sum_{t=0}^\infty \e(1-\e)^t c(b(t),u(t))\right],
$$
where the passage to the limit follows from the
dominated convergence theorem.
Since this inequality holds for any $\pi\in\Pi$,
we obtain $\e V_\e(b(0))\leq h_\e(b(0))$.

Define the Bellman argmin correspondence
$$
\psi(b) \BYDEF \operatorname*{argmin}_{u\in\cl U(b)}
\left\{
c(b,u)+(1-\e)\sum_{s\in S}
P(s\mid b,u)V_\e(F(b,u,s))
\right\}.
$$
By Berge's maximum theorem
\cite[Thm.~14.30]{aliprantis1994infinite},
$\psi(\cdot)$ is upper semicontinuous with nonempty
compact values, and hence weakly measurable.
By the measurable selection theorem
\cite[Thm.~14.86]{aliprantis1994infinite},
there exists a Borel-measurable function
$\mu^*:\Delta_n\to U$ such that
$$
\mu^*(b)\in\psi(b),\quad \forall b\in\Delta_n.
$$
Let $\pi^*=\{\mu^*,\mu^*,\ldots\}\in\Pi$ denote the
corresponding stationary control plan.
Along the trajectory $(b^*(t),u^*(t))$ generated by
$\pi^*$, the Bellman inequality holds with equality.
Thus, repeating the above telescoping argument yields
$$
\e V_\e(b(0)) =
E\left[\sum_{t=0}^\infty
\e(1-\e)^t c(b^*(t),u^*(t))\right]
\geq h_\e(b(0)).
$$
Combining the two inequalities yields
$\e V_\e(b(0))=h_\e(b(0))$ and establishes the
optimality of $\pi^*$ for every initial belief.
\end{proof}

\subsection{Unnormalized polynomial dynamics}
For $P(s\mid b,u)>0$, the belief dynamics $F(b,u,s)$
are rational functions of the state and control variables. Consequently, the corresponding balance constraints generally involve moments of rational functions rather than polynomials, preventing a direct application of the standard Moment-SoS hierarchy.

To obtain a polynomial system, we consider the dynamics on the unnormalized belief state $y \in Y  \subset \mathbb{R}^{n+1}_+$:
\begin{equation}\label{eq:pomdp_dyn_unnorm}
\begin{split}
y(t+1) &= f(y(t), u(t), s(t+1)) \\
& = B_{s(t+1)}(u(t))[P(u(t))]^T y(t).
\end{split}
\end{equation}
Note that the unnormalized transition function $f(y,u,s)$ is  polynomial in both $y$ and $u$. We set $Y=\{y\in\mathbb{R}_+^{n+1}\mid \mathbf{1}^Ty\leq 1\}$, noting that $\|f(y,u,s)\|_1\leq\|y\|_1$ implies
$y(t)\in Y$ for all $t$. For any $y\neq0$ and $b=y/\|y\|_1$, we have
$$
\|f(y,u,s)\|_1=\|y\|_1 P(s\mid b,u).
$$
Thus, if $P(s\mid b,u)=0$, then $f(y,u,s)=0$.
Moreover, since $f(0,u,s)=0$ for all $u$ and $s$,
the origin is absorbing.

\noindent For each $y \in Y\setminus\{0\}$, the set of admissible
controls is determined by the normalized belief
$b = y / \|y\|_1$:
$$
u(t) \in \tilde{\mathcal{U}}\big(y(t)\big) \ \ \textup{with} \ \ \tilde{\mathcal{U}}(y)  \BYDEF \cl U \left(\frac{y}{\|y\|_1}\right), \ \ \tilde{\cl U}(0) \BYDEF U.
$$
Let $\tilde{\Pi}$ denote the set of all sequences of
Borel-measurable selections of $\tilde{\cl U}(\cdot)$.
The two classes of control plans are distinguished
by their domains:
$$
\begin{aligned}
\Pi &: \quad \pi_t:\Delta_n\to U,\\
\tilde{\Pi} &: \quad \pi_t:Y\to U.
\end{aligned}
$$
Thus, policies in $\Pi$ depend only on the normalized
belief, whereas policies in $\tilde{\Pi}$ may also
depend on its mass $\|y\|_1$.

Let the set of feasible state-control pairs be the graph of the induced correspondence:
$$
G \BYDEF \big\{ (y,u) : y \in Y,\, u \in \tilde{U}(y)\big\},
$$
which is a compact subset of $Y \times U$ due to the upper semicontinuity of the compact-valued map $\tilde{\cl U}(\cdot)$.

For any control plan $\pi\in \tilde{\Pi}$ and any initial condition $y(0)\in Y $, let $(y^{\pi, y(0)}(\cdot), u^{\pi,  y(0)}(\cdot)) $ stand for the state-control trajectory obtained in accordance with \eqref{eq:pomdp_dyn_unnorm} and $u(t) = \pi_t(y(t))$. 

We define the Bellman operator $\tilde{\mathcal{T}}(\cdot)$ acting on continuous functions $q : Y \to \mathbb{R}$ by
\begin{equation}\label{eq:bellman_unnorm}
\tilde{\mathcal{T}}(q)(y) = \min_{u \in \tilde{U}(y)} \Big\{ c(y,u) + (1-\e)\sum_{s \in S} q\big(f(y,u,s)\big) \Big\},
\end{equation}
where $c(y,u) = \bar{c}(u)^T y$. Here, with a slight abuse of notation, we reuse $c$ to denote the unnormalized cost. 


Denote by $V_\e(b)$ and $\tilde V_\e(y)$ the optimal value functions of the normalized problem \eqref{eq:bellman_normalized} and the unnormalized problem \eqref{eq:bellman_unnorm}, respectively.  
They are directly related as follows:

\begin{lemma}\label{lem:val_equivalence}
For any unnormalized belief $y \in Y \setminus \{0\}$ and its corresponding normalized belief $b = y / \|y\|_1$,
\begin{equation}\label{eq:val_equivalence}
\tilde V_\e(y) = \|y\|_1\, V_\e(b).
\end{equation}
Moreover, the corresponding Bellman-minimizing actions coincide, and $\tilde V_\e(0)=0$.
\end{lemma}
\begin{proof}
Since $f(0,u,s)=0$ and $c(0,u)=0$, the value iterations
initialized at $\tilde V_0=0$ satisfy $\tilde V_n(0)=0$
for all $n\geq0$. Henceforth, assume $y\neq0$.
Let $\tilde{V}_0(y) = 0$ and $V_0(b) = 0$. The relationship holds for the base case: $\tilde{V}_1(y) = \min_{u\in \tilde{U}(y)} c(y,u) = \|y\|_1 \min_{u \in \cl U(b)} c(b,u) = \|y\|_1 V_1(b)$. Assume $\tilde{V}_n(y) = \|y\|_1 V_n(b)$ for some $n \ge 1$. Then,
{\small
\begin{align*}
    \tilde{V}_{n+1}(y) &= \min_{u \in \tilde{U}(y)} \{c(y,u) + (1-\e)\sum_{s \in S} \tilde{V}_n(f(y,u,s))\} \\
    &= \min_{u \in \tilde{U}(y)} \{\|y\|_1 c(b,u) + (1-\e)\sum_{s \in S} \|f(y,u,s)\|_1 V_n(F(b,u,s))\} \\
    &= \min_{u \in \tilde{U}(y)} \{\|y\|_1 c(b,u) + (1-\e)\sum_{s \in S} \|y\|_1 P(s|b,u) V_n(F(b,u,s))\} \\
    &= \|y\|_1 \min_{u \in \cl U(b)} \{c(b,u) + (1-\e)\sum_{s \in S} P(s|b,u) V_n(F(b,u,s))\} \\
    &= \|y\|_1 V_{n+1}(b).
\end{align*}}
The relation holds by induction. Taking the limit as
$n \to \infty$, we obtain $\tilde{V}_\e(y) = \|y\|_1 V_\e(b)$.
The uniqueness of the unnormalized fixed point in the weighted space follows from \Cref{lem:T_properties}(iii).
Since $\|y\|_1$ is positive and independent of $u$,
the sets of Bellman-minimizing actions coincide at
corresponding beliefs.
\end{proof}

\begin{remark}
The unnormalized Bellman operator defined in \eqref{eq:bellman_unnorm} can be viewed as an infinite-dimensional analogue to the dynamic programming equations derived via the change-of-measure approach in \cite[Eq. (IV.20)]{charalambous2026simplified}. Due to the homogeneity of $\tilde{V}_\epsilon$ following from \Cref{lem:val_equivalence}, the change in measure and the rescaling utilized in the aforementioned paper cancel out in our framework, yielding \eqref{eq:bellman_unnorm}.
\end{remark}

\section{The infinite-dimensional linear programming formulation}\label{sec:idlp_form}
This section develops an infinite-dimensional linear programming (IDLP) formulation of the POMDP over unnormalized beliefs. Although the unnormalized dynamics are polynomial, the associated Bellman operator is not necessarily contractive in the standard supremum norm, and the corresponding unweighted IDLP formulation may be infeasible. To resolve this, we introduce an $\ell_1$-weighted Banach space to restore contractivity, enabling a well-posed primal-dual IDLP framework with strong duality and exact optimality guarantees.
\subsection{Motivation for weighted formulation}
A standard approach to solving continuous-state MDPs is to formulate the Bellman equation as an infinite-dimensional linear program over occupational measures \cite{hernandez2012discrete, puterman1990markov, krishnamurthy2016partially}. However, applying this to our unnormalized Bellman operator reveals a flaw: the resulting occupational measure problem may be infeasible. To see this, consider the standard linear program derived from the unnormalized Bellman equation \eqref{eq:bellman_unnorm}: 
$$
\textbf{D}^* = \sup_{\ph \in C(Y)} \e \ph(y(0)), 
$$
$$
s.t. \ \ c(y,u) + (1-\e)\sum_{s \in S} \ph(f(y,u,s)) - \ph(y) \ge 0, \ \forall (y,u) \in G.
$$
The corresponding dual program over the cone of finite nonnegative Borel measures $\mathcal M_+(G)$ is 
\begin{equation}\label{eq:unweighted_dual}
\textbf{P}^* = \inf_{\g \in \mathcal{W}(\e, y(0))} \int_G c(y,u) \g(dy,du),
\end{equation}
where the feasible set of measures is defined as
\begin{equation}\label{eq:unweighted_feasibility}
\begin{aligned}
\mathcal{W}(\e, y(0)) \BYDEF \bigg\{ \g \in \cl M_+(G) \mid 
&\int_G \Big( \ph(y) - (1-\e) \sum_{s \in S} \ph(f(y,u,s)) \Big) \g(dy,du) = \e \ph(y(0)), \ \forall \ph \in C(Y) \bigg\}.
\end{aligned}
\end{equation}
The set $\mathcal{W}(\e, y(0))$ can be nonempty only if the discount factor satisfies $(1-\e) < 1/|S|$, where $|S|$ is the cardinality of the observation space $S$.  
Indeed, taking the test function $\ph(y) = 1$, we have for any $\g \in \cl W(\e, y_0)$ that
$$
\g(G) - (1-\e)|S|\g(G) = \e.
$$
Since $\e>0$ and $\g(G)\geq 0$, feasibility requires
$(1-\e)|S|<1$.

\noindent This restriction in the standard unweighted formulation motivates the introduction of an $\ell_1$-weighted framework, developed presently.  

Define the weight function $w:Y \to \mathbb{R}_+$ by
$$
w(y) \BYDEF \|y\|_1.
$$
As shown by the following proposition,  this weight satisfies a Lyapunov-type condition (see, e.g., \cite[Notes on \S 7.3, Note 3, and Prop. 8.3.9]{hernandez2012further}) for the unnormalized POMDP dynamics.

\begin{proposition}
For the unnormalized belief dynamics $f(y,u,s)$ defined in \eqref{eq:pomdp_dyn_unnorm} and weight $w(y)=\|y\|_1$, the following equality holds for all $(y,u) \in G$:
\begin{equation}\label{eq:pomdp_lyapunov}
\sum_{s \in S} w(f(y,u,s)) = w(y).
\end{equation}
\end{proposition}
\begin{proof}
For $y=0$, the equality holds trivially. For $y\neq 0$,
let $b=y/\|y\|_1$. The probability of a specific observation $s$ given a belief $b$ is $$P(s|b,u) = \mathbf{1}^T B_s(u) [P(u)]^T b = \| B_s(u) [P(u)]^T b \|_1.$$ Hence,
\begin{align*}
\sum_{s \in S} w(f(y,u,s)) &= \sum_{s \in S} \| B_s(u) [P(u)]^T y \|_1 \\
&= \|y\|_1 \sum_{s \in S} \| B_s(u) [P(u)]^T b \|_1 \\
&= \|y\|_1 \sum_{s \in S} P(s|b,u) = \|y\|_1 = w(y).
\end{align*}
\end{proof}
\noindent This property of the unnormalized POMDP dynamics enables the Bellman equation \eqref{eq:bellman_normalized} to be reformulated as an infinite-dimensional linear program in a weighted function space.

\noindent Let $w(y) \BYDEF \norm{y}_1$ and define the weighted semi-norm $\norm{\cdot}_{w,Y}$:
$$
\|q\|_{w, Y} = \sup_{y \in Y, w(y) \neq 0} |q(y)| / w(y).
$$
We also define the space of weighted lower semi-continuous functions $LS_w(Y)$ on $Y$ by
$$
LS_w(Y) = \{q \in LS(Y) \mid q(0)=0,\ 
\|q\|_{w,Y}<\infty\},
$$
where $LS(Y)$ denotes the set of bounded lower
semi-continuous functions.  Since $w(y)=0$ if and only if $y=0$, the condition
$q(0)=0$ ensures that
$d(q_1,q_2)\BYDEF\|q_1-q_2\|_{w,Y}$
defines a metric on $LS_w(Y)$.
\begin{lemma}\label{lem:Bw_banach}
    The metric space $(LS_w(Y), \|\cdot\|_{w, Y})$ is complete.
\end{lemma}
\begin{proof}
This is readily verified by noting that the boundedness of $w(y)$ on $Y$ ensures that any Cauchy sequence in $\|\cdot\|_{w,Y}$ is uniformly Cauchy. It thus converges
uniformly to a limit in $LS(Y)$ which vanishes at the origin. Standard arguments show that the limit has finite weighted norm and that convergence also holds in the weighted metric.
\end{proof}
Contractivity is restored through this weighted space, as shown below.
\begin{lemma}\label{lem:T_properties}
The operator $\tilde{\mathcal{T}}$ satisfies the following properties:
\begin{enumerate}[label=(\roman*)]
    \item $\tilde{\mathcal{T}}$ maps $LS_w(Y)$ into itself.
    \item $\tilde{\mathcal{T}}$ is a contraction on the complete metric space $(LS_w(Y), \|\cdot\|_{w,Y})$.
    \item $\tilde{\mathcal{T}}$ admits a unique fixed point
    $\tilde{V}_\e(\cdot)\in LS_w(Y)$.
    \item $\tilde{V}_\e$ is continuous on $Y$.
    \item For $y(0)\neq0$, the fixed point satisfies
    \begin{equation}\label{eq:value_function_sum}
        \e \tilde{V}_\e(y(0)) = \|y(0)\|_1\, h_\e(b(0)),
    \end{equation}
    where $b(0) = y(0) / \|y(0)\|_1$.
\end{enumerate}
\end{lemma}
\begin{proof}
(i) For any $q\in LS_w(Y)$, the function
$$
(y,u)\mapsto c(y,u)+(1-\e)\sum_{s\in S}q(f(y,u,s))
$$
is lower semicontinuous. By the upper semicontinuity of
the nonempty compact-valued map $\tilde{\cl U}(\cdot)$,
$\tilde{\mathcal T}q$ is lower semicontinuous
\cite[Lem.~14.29]{aliprantis1994infinite}.
Moreover, $(\tilde{\mathcal T}q)(0)=0$ and, by
\eqref{eq:pomdp_lyapunov},
$$
\|\tilde{\mathcal T}q\|_{w,Y}
\leq \max_{u\in U}\|\bar c(u)\|_\infty
+(1-\e)\|q\|_{w,Y}<\infty.
$$
Hence, $\tilde{\mathcal T}q\in LS_w(Y)$.\\
(ii) By \eqref{eq:pomdp_lyapunov}, we have
\begin{align*}
|(\tilde{\mathcal T}q_1)(y)-(\tilde{\mathcal T}q_2)(y)|&\leq (1-\e)\sup_{u\in\tilde{\cl U}(y)}
\sum_{s\in S}|q_1(f(y,u,s))-q_2(f(y,u,s))|\\
&\leq (1-\e)\|q_1-q_2\|_{w,Y}w(y).
\end{align*}
Hence,
$$
\|\tilde{\mathcal T}q_1-\tilde{\mathcal T}q_2\|_{w,Y}
\leq (1-\e)\|q_1-q_2\|_{w,Y}.
$$
(iii) Existence and uniqueness follow from (i), (ii),
and the Contraction Mapping Theorem
\cite[Sec.~10]{luenberger1997optimization}. \\
(iv) Follows from \eqref{eq:val_equivalence}
and the continuity and boundedness of $V_\e$.\\
(v) Follows from \eqref{eq:val_fixed_point} and \eqref{eq:val_equivalence}.
\end{proof}

\subsection{Weighted primal-dual IDLP formulation}
Having confirmed that the Bellman operator is well-behaved in $LS_w(Y)$, we now introduce the functional spaces used in the weighted IDLP formulation. For any continuous function $q: G \to \mathbb{R}$, define the weighted norm
$$
\|q\|_w \BYDEF \sup_{(y,u) \in G,\ w(y)\neq 0} \frac{|q(y,u)|}{w(y)}.
$$
Let $C_w(Y)$ (resp.\ $C_w(G)$) be the space of
continuous functions on $Y$ (resp.\ on $G$) with
finite $\norm{\cdot}_{w,Y}$ (resp.\ $\norm{\cdot}_w$)
norm, vanishing on the zero set of $w$.

The dual space of $C_w(G)$, denoted $C_w(G)^*$, is the set of all bounded linear functionals $\lambda: C_w(G) \to \mathbb{R}$. It is a normed vector space equipped with the standard operator norm induced by $\|\cdot\|_w$:
\begin{equation}\label{eq:operator_norm}
\|\lambda\|_w \BYDEF \sup_{q \in C_w(G), \ \|q\|_w \le 1} |\apply{\lambda}{q}|, 
\end{equation}
where $\apply{\lambda}{q}$ denotes the action of the functional $\lambda$ on the function $q$.
\begin{proposition}
The space $(C_w(G), \|\cdot\|_w)$ is a Banach space. Consequently, its dual space $(C_w(G)^*, \|\cdot\|_w)$ is also a Banach space.
\end{proposition}
{\color{black} We equip $C_w(G)^*$ with its weak$^*$ topology (pointwise convergence on $C_w(G)$). In particular, a sequence $\{\lambda_n\}$ converges weak$^*$ to $\lambda$ if and only if}
$$ 
\lim_{n\to\infty} \apply{\lambda_n}{q} = \apply{\lambda}{q} \quad \text{for all } q \in C_w(G). 
$$
Let $C_{w,+}(G)^*$ denote the cone of positive linear functionals in $C_w(G)^*$, that is,
$$
C_{w,+}(G)^* \BYDEF \{\lambda \in C_w(G)^* \mid \langle \lambda, q \rangle \ge 0 \quad \text{for all } q \in C_w(G), \ q \ge 0 \}.
$$
\begin{lemma}\label{lem:operator_norm_equivalence}
Let $\lambda \in C_{w,+}(G)^*$ be a positive linear functional.  
Then its operator norm, defined in \eqref{eq:operator_norm}, satisfies
$$\|\lambda\|_w = \apply{\lambda}{w}.$$
\end{lemma}
\begin{proof}
For any $q \in C_w(G)$ with $\|q\|_w \le 1$, we have $|q(y,u)| \le w(y)$, which implies $-w(y) \le q(y,u) \le w(y)$. By positivity of $\lambda$, this gives $-\apply{\lambda}{w} \le \apply{\lambda}{q} \le \apply{\lambda}{w}$, so $|\apply{\lambda}{q}| \le \apply{\lambda}{w}$. Taking the supremum over all such $q$ yields $\|\lambda\|_w \le \apply{\lambda}{w}$. For the other direction, note that $w \in C_w(G)$ and $\|w\|_w = 1$. Thus, $\|\lambda\|_w \ge |\apply{\lambda}{w}| = \apply{\lambda}{w}$.
\end{proof}
Given a control plan $\pi\in \tilde{\Pi} $ and an initial condition $y(0)\in Y$, we define the corresponding \textit{occupational functional} $\l^{\pi, y(0), \e}$ by its action on any test function $q \in C_w(G)$:
\begin{equation}\label{eq:occ_functional_def}
\apply{\l^{\pi, y(0), \e}}{q} \BYDEF \e \sum_{t=0}^{\infty} (1-\e)^t \sum_{s(1),\dots,s(t) \in S^t} q(y(t), u(t)),
\end{equation}
where the inner sum runs over all possible observation sequences of length $t$. 
Note that, unlike the usual formulation in stochastic control, this expression does not take an expectation with respect to a probability distribution over observations. Since the observation probabilities $P(s\mid b,u)$ are absorbed into the unnormalized dynamic $f(y,u,s)$, the standard expectation translates into a deterministic sum over every possible observation sequence, acting as a $t$-step analogue to the sum in \eqref{eq:bellman_unnorm}.

Let $\Lambda_{\e}(y(0)) \BYDEF \bigcup_{\pi\in\tilde{\Pi}}\{\l^{\pi ,  y(0),\e}\}$ be the set of all such functionals. By \Cref{lem:T_properties}(v) and the proof of \Cref{prop:strong_duality}, for all $y(0)\in Y\setminus\{0\}$ and $b(0)=y(0)/\|y(0)\|_1$,
\begin{equation}\label{A3-functional}
\norm{y(0)}_1 h_\e(b(0)) = \min_{\l \in \Lambda_{\e}(y(0))} \apply{\l}{c}.
\end{equation}
The following lemma confirms that the occupational functionals are bounded linear functionals. 
\begin{lemma}\label{lem:occ_functionals_bounded}
The set of occupational functionals $\Lambda_\e(y(0))$ is contained in $C_w(G)^*$.
\end{lemma}
\begin{proof}
    Let $\l \in \Lambda_\e(y(0))$ be an arbitrary
    occupational functional. By \eqref{eq:occ_functional_def},
    \begin{equation}\label{eq:occ_functionals_bounded_1}
    \apply{\l}{w} = \e \sum_{t=0}^{\infty} (1-\e)^t
    \sum_{s(1),\dots,s(t) \in S^t} w(y^{\pi,y(0)}(t)).
    \end{equation}
    From the fact $y^{\pi,y(0)}(t+1) =
    f(y^{\pi,y(0)}(t),u^{\pi,y(0)}(t),s(t+1))$,
    and by repeated application of \eqref{eq:pomdp_lyapunov},
    we attain
    \begin{equation}\label{eq:occ_functionals_bounded_2}
    \sum_{s(1),\dots,s(t) \in S^t} w(y(t))
    = w(y(0)) \quad \forall t \ge 0,
    \end{equation}
    where $y(t)$ is the state reached following the
    specific observation sequence $s(1),\ldots,s(t)$.
    Combining \eqref{eq:occ_functionals_bounded_1} and
    \eqref{eq:occ_functionals_bounded_2}, we have
    \begin{equation}\label{eq:occ_functionals_bounded_3}
    \apply{\l}{w} = \e \sum_{t=0}^{\infty}
    (1-\e)^t w(y(0)) = w(y(0)).
    \end{equation}
    Since $|q(y,u)|\leq \|q\|_w w(y)$, the series defining
    $\apply{\l}{q}$ converges absolutely and
    $|\apply{\l}{q}|\leq \|q\|_w w(y(0))$.
    Thus, $\l\in C_{w,+}(G)^*$ and, by Lemma
    \ref{lem:operator_norm_equivalence},
    $\|\l\|_w=\apply{\l}{w}=w(y(0))$.
\end{proof}
We now introduce the \textit{weighted} infinite-dimensional linear program (IDLP):
\begin{equation}\label{eq:idlp_primal_weighted}
c^*(\e, y(0)) = \inf_{\lambda \in W(\e, y(0))} \apply{\lambda}{c},
\end{equation}
where the feasible set is
\begin{equation}\label{eq:idlp_primal_set}
W(\e, y(0)) = \Big\{ \lambda \in C_{w,+}(G)^* \mid \apply{\lambda}{\mathcal{L}\ph} = \e \ph(y(0)), \quad \forall \ph \in C_w(Y) \Big\},
\end{equation}
and the linear operator $\mathcal{L} : C_w(Y) \to C_w(G)$ is defined by
$$
(\mathcal{L}\ph)(y,u) \BYDEF \ph(y) - (1-\e)\sum_{s \in S} \ph(f(y,u,s)).
$$
The set $W(\e, y(0))$ is nonempty since $\tilde{U}(y)$ is nonempty for all $y \in Y$ (see proof of \Cref{thm:main_idlp}).  
Moreover, it is also straightforward to verify that $W(\e, y(0))$ is convex and weak$^*$ compact in $C_w(G)^*$.

\noindent Unlike the unweighted feasibility set \eqref{eq:unweighted_feasibility}, the feasible set of \eqref{eq:idlp_primal_weighted} is not necessarily empty even when $(1-\e) \ge 1/|S|$, since $1 \notin C_w(Y)$. Taking $\phi(y) = w(y)$ as a test function in \eqref{eq:idlp_primal_weighted} and using \eqref{eq:pomdp_lyapunov} yields
$$ \apply{\lambda}{w(y) - (1-\e)\sum_{s \in S} w(f(y,u,s))} = \apply{\lambda}{\e w(y)} = \e w(y(0)). $$
Hence, by \Cref{lem:operator_norm_equivalence}, any $\l \in W(\e, y(0))$ satisfies 
$$
\norm{\l}_w = \apply{\l}{w} = w(y(0)),
$$ 
providing a uniform bound on the weighted norm of feasible functionals.

The corresponding dual program to \eqref{eq:idlp_primal_weighted} is
\begin{equation}\label{eq:idlp_dual_weighted}
\begin{aligned}
\mu^*( \e, y(0)) = &\sup_{\psi \in C_w(Y)} \quad  \e \psi(y(0)) \\
&\text{s.t.}  \quad c(y,u) - (\mathcal{L}\psi)(y,u) \ge 0, \quad \forall (y,u) \in G.
\end{aligned}
\end{equation}

A related weighted primal-dual pair was considered in \cite{hernandez2012discrete}, where weighting was introduced to accommodate functions unbounded in the sup-norm.  
In contrast, our framework employs weighting to counteract the expansive effect of the operator $\cl L$.
\begin{proposition}\label{prop:strong_duality}
The following strong duality relation holds:
\begin{equation}\label{eq:strong_duality}
c^*(\e,y(0))= \mu^*( \e, y(0)) \quad \forall \e\in (0,1).
\end{equation}
\end{proposition}
\begin{proof} 
The proof is given in Appendix \ref{app:proof_strong_duality}. 
\end{proof}
\begin{theorem}\label{thm:main_idlp} 
    The following properties hold:
    \begin{enumerate}[label=(\roman*)]
        \item The following sets are equal:
        \begin{equation}\label{convergence-to-W-dis}
        \overline{\mathrm{co}}\,\Lambda_{\e}(y(0))=W(\e,y(0)) \quad \forall \e\in (0,1),
        \end{equation}
        where $\overline{\mathrm{co}} $ stands for the closed convex hull in the weak$^*$ topology.
        \item For any $y(0) \in Y \setminus \{0\}$ and $b(0) = y(0) / \norm{y(0)}_1$:
        \begin{equation}\label{convergence-to-W-dis-3}
        \norm{y(0)}_1 h_\e(b(0)) = c^*(\e,y(0)) \quad \forall \e\in (0,1).
        \end{equation}
        \item The function $\tilde V_\e(\cdot)$ is an optimal solution to the dual problem \eqref{eq:idlp_dual_weighted}.
    \end{enumerate}
\end{theorem}
\begin{proof} 
The proofs are given in Appendix \ref{app:proofs_idlp_validity}.
\end{proof}
The following theorem shows that the solution $\psi^* \in C_w(Y)$ to the dual problem $\mu^*(\e, y(0))$ serves the same role as the value function in the dynamic programming formulation. 
\begin{theorem}\label{thm:feedback_idlp}
    Let $\psi^* \in C_w(Y)$ be an optimal solution to the dual problem \eqref{eq:idlp_dual_weighted}. A control plan $\pi \in \tilde{\Pi}$ is optimal if and only if the corresponding state-control trajectory $(y^{\pi,y(0)}(t), u^{\pi,y(0)}(t))$ generated from the initial state $y(0)$ satisfies the Bellman equality for all $t=0, 1, \dots$ and every observation history $s(\cdot)$:
\begin{equation}\label{eq:bellman_on_path_proof}
\begin{split}
\psi^*(y^{\pi,y(0)}(t)) =\ & c(y^{\pi,y(0)}(t),u^{\pi,y(0)}(t))  + (1-\e)\sum_{s \in S}\psi^*(f(y^{\pi,y(0)}(t),u^{\pi,y(0)}(t),s)).
\end{split}
\end{equation}
In particular, the action $u^{\pi, y(0)}(t)$ minimizes the right-hand side at the state $y^{\pi, y(0)}(t)$:
\begin{equation}\label{eq:argmin_on_path}
\begin{split}
u^{\pi,y(0)}(t) \in \underset{ u \in \tilde{\cl U}(y^{\pi,y(0)}(t))}{\operatorname{argmin}} \Big\{ &c(y^{\pi,y(0)}(t),u) + (1-\e)\sum_{s \in S}\psi^*(f(y^{\pi,y(0)}(t),u,s)) \Big\}.
\end{split}
\end{equation}
\end{theorem}
\begin{proof}
The proof is given in Appendix \ref{app:feedback_idlp}.
\end{proof}

\section{Finite-constraint and Moment-SoS relaxations}\label{sec:truncations}
In the previous section, the POMDP was reformulated as an infinite-dimensional linear program over a weighted Banach space. To render this computationally tractable, we introduce a two-level approximation scheme. First, in \Cref{sec:silp_relaxation}, we truncate the infinite constraint space to a finite basis of $N$ {\color{black} polynomial test functions in $C_w(Y)$, yielding a semi-infinite linear program.} 
Second, in \Cref{sec:gmp_mom_sos}, we cast the SILP as a generalized moment problem (GMP) and relax the infinite-dimensional measure space using a degree $\ell$ Moment-Sum-of-Squares relaxation hierarchy. This reduces the problem to a finite-dimensional semi-definite program (SDP) whose value converges to the SILP value as $\ell\rightarrow\infty$ for fixed $N$. The SILP values in turn converge to the IDLP value as $N\rightarrow\infty$, under the assumptions established below.

\subsection{The Semi-Infinite Linear Programming (SILP) relaxation ($N$-relaxation)}\label{sec:silp_relaxation}
To connect our IDLP framework to polynomial optimization tools, we restrict the space of test functions $C_w(Y)$ to a finite-dimensional subspace. This yields a semi-infinite linear programming (SILP) relaxation of the IDLP. To formalize this, we first establish that the IDLP feasible set $W(\e, y(0))$ can be fully characterized by weighted polynomial test functions:
\begin{equation*}
w \cdot P(Y) \BYDEF \{ q \in C(Y) \mid \exists p \in P(Y), \ q(y) = w(y) p(y), \quad \forall y \in Y \}.
\end{equation*}
Define
\begin{equation*}
        W_P(\e,y(0)) \BYDEF \bigg\{ \l \in C_{w,+}(G)^* \mid   \apply{\l}{\cl L\ph} = \e  \ph(y(0)), \quad \forall \ph \in w \cdot P(Y) \bigg\}. 
\end{equation*}
Note that $w\cdot P(Y)$ is not dense in $C_w(Y)$
with respect to the weighted norm. Nevertheless,
the positivity of the functionals and the
discounted balance constraints allow us to
characterize $W(\e,y(0))$ using weighted
polynomial test functions.
\begin{lemma}\label{lem:W_polynomial_rep}
For any $\e \in (0,1)$ and $y(0) \in Y$, we have
$$
    W(\e,y(0)) = W_P(\e, y(0)).
$$ 
\end{lemma}
\begin{proof}
The proof relies on the Riesz-Markov-Kakutani representation theorem and a bounding argument to show the representing measure has no point mass at the origin. The proof is found in \Cref{sec:W_polynomial_rep_proof}.
\end{proof}
{\color{black} Let $\{\ph_i\}_{i\geq1}\subset C_w(Y)$ be a linearly independent family of polynomials with $\ph_1=w$ and $wP(Y)\subseteq\operatorname{span}\{\ph_i:i\geq1\}$. A natural choice, for a polynomial basis $\{p_i\}_{i\geq1}$ with $p_1=1$, is:}
\begin{equation}\label{eq:weighted_polys}
\{\ph_i(y)\}_{i=1}^\infty \quad \text{with} \quad \ph_i(y) \BYDEF w(y)p_i(y).
\end{equation}
Noting that each $\ph_i \in C_w(Y)$, we define an $N$-th order finite-constraint relaxation to the primal IDLP \eqref{eq:idlp_primal_weighted}. Let
\begin{equation}\label{eq:silp_primal_N}
c_N^*(\e, y(0)) \BYDEF \min_{\l \in W_N(\e, y(0))} \apply{\l}{c},
\end{equation}
where
\begin{equation}\label{eq:silp_con_N}
\begin{aligned}
W_N(\e,y(0)) \BYDEF \bigg\{ &\l \in C_{w,+}(G)^* \mid   \apply{\l}{\ph_i(y) - (1-\e)\sum_{s \in S}\ph_i(f(y,u,s))} = \e \ph_i(y(0)), \ \forall i = 1, \dots, N \bigg\}.
\end{aligned}
\end{equation}

Since $\ph_1=w$, every $\l\in W_N(\e,y(0))$ satisfies $\|\l\|_w=\apply{\l}{w}=w(y(0))$. Moreover, $W_N(\e,y(0))$ is nonempty and weak$^*$ closed. Hence, by the Banach-Alaoglu theorem, $W_N(\e,y(0))$ is weak$^*$ compact and the minimum in \eqref{eq:silp_primal_N} is attained.


\begin{remark}\label{rem:non_metrizable}
The weak$^*$ topology on the closed unit ball of a
dual space is metrizable if and only if its predual
space is separable
\cite[Theorem~5.34]{aliprantis1994infinite}.
Here, $C_w(G)$ is isometrically isomorphic to $C_b(Z)$
over the non-compact set
$Z=\{(y,u)\in G\mid w(y)\neq0\}$
(see \Cref{lem:Cw_isomorphism}), which is not separable.
Hence, the closed unit ball of $C_w(G)^*$ is not
weak$^*$ metrizable, and the bounded feasible sets
$W_N(\e,y(0))$ are not necessarily metrizable.
We therefore characterize the asymptotic convergence
in \Cref{prop:N-approx-con} via nested intersections
and weak$^*$ convergence of optimal solutions.
\end{remark}

\begin{proposition}\label{prop:N-approx-con}
    Let $y(0)\in Y\setminus\{0\}$ and
    $b(0) = y(0) / \norm{y(0)}_1$. The following relations hold:
    \begin{enumerate}[label=(\roman*)]
        \item The finite-constraint feasible sets recover the feasible set via nested intersection: 
        $$ \bigcap_{N=1}^\infty W_N(\e,y(0)) = W(\e, y(0)). $$
        Consequently, if $\{\l^N\}_{N=1}^\infty$ is a sequence such that $\l^N \in W_N(\e, y(0))$ for each $N$, then any weak$^*$ limit point of this sequence belongs to $W(\e, y(0))$.
        \item $\lim_{N \to \infty} c_N^*(\e, y(0)) = \norm{y(0)}_1  h_\e(b(0))$.
        \item If the optimal solution $\l^*$ of problem \eqref{eq:idlp_primal_weighted} is unique, then $\lim_{N \to \infty} \l^N = \l^*$ in the weak$^*$ topology, where $\l^N$ is any optimal solution of \eqref{eq:silp_primal_N}.
    \end{enumerate}
\end{proposition}

\begin{proof}
    {\color{black} (i) Since $W\subseteq\bigcap_N W_N\subseteq W_P=W$ by the spanning condition and \Cref{lem:W_polynomial_rep},} 
    \begin{equation}\label{eq:nested_intersection}
    {\color{black} \bigcap_{N=1}^\infty W_N(\e,y(0)) = W(\e,y(0)).} 
    \end{equation}
    Let $\bar{\l}$ be a weak$^*$ limit point of a sequence $\{\l^N\}_{N=1}^\infty$ where $\l^N \in W_N(\e, y(0))$. For any fixed $k \ge 1$, $\l^N \in W_k(\e, y(0))$ for all $N \ge k$. As $W_k(\e, y(0))$ is weak$^*$ closed, $\bar{\l} \in W_k(\e, y(0))$. Holding for all $k$, \eqref{eq:nested_intersection} yields $\bar{\l} \in W(\e, y(0))$.

    (ii) The nested structure $W_N \supset W_{N+1}$ ensures the optimal values $\{c_N^*(\e, y(0))\}$ are non-decreasing and bounded by $c^*(\e, y(0))$. Thus, $\bar{c} \BYDEF \lim_{N \to \infty} c_N^*(\e, y(0)) \le c^*(\e, y(0))$.
    
    Assume $\bar{c} < c^*(\e, y(0))$ and define the level sets:
    $$ 
    K_N \BYDEF \big\{ \l \in W_N(\e, y(0)) \mid \apply{\l}{c} \le \bar{c} \big\}. 
    $$
   {\color{black} Since $\phi_1=w$,} the constraint for $i=1$ guarantees $\apply{\lambda}{w} = w(y(0))$ for all $\lambda \in W_N$. This uniformly bounds the $w$-norm, meaning the sets $K_N$ are non-empty, nested, and weak$^*$ compact.  By the finite intersection property, $\bigcap_{N=1}^\infty K_N \neq \emptyset$. Substituting \eqref{eq:nested_intersection} yields:
    $$ 
    \bigcap_{N=1}^\infty K_N = \big\{ \l \in W(\e, y(0)) \mid \apply{\l}{c} \le \bar{c} \big\} \neq \emptyset.
    $$
    This contradicts the optimality of $c^*(\e, y(0))$. Thus, $\bar{c} = c^*(\e, y(0)) = \norm{y(0)}_1 h_\e(b(0))$ via \Cref{thm:main_idlp}(ii).
    
    (iii) Assume $\l^*$ is unique. {\color{black} As in (ii), define the level sets:
    $$
    K_N^* \BYDEF \big\{ \l \in W_N(\e,y(0)) \mid \apply{\l}{c} \le c^*(\e,y(0)) \big\}.
    $$
    Since $c_N^*\leq c^*$, we have $\l^N\in K_N^*$ for all $N$. The sets $K_N^*$ are non-empty, nested, and weak$^*$ compact. By \eqref{eq:nested_intersection} and the uniqueness of $\l^*$,
    $$
    \bigcap_{N=1}^\infty K_N^* = \{\l^*\}.
    $$
    Let $V$ be any weak$^*$-open neighborhood of $\l^*$. The sets $K_N^*\setminus V$ are nested and weak$^*$ compact. Since $\bigcap_{N=1}^\infty(K_N^*\setminus V)=\emptyset$, the finite intersection property implies that $K_N^*\setminus V=\emptyset$ for all sufficiently large $N$. Thus, $\l^N\in V$ for all sufficiently large $N$, yielding weak$^*$ convergence of $\l^N$ to $\l^*$.}
\end{proof}

\noindent The dual to \eqref{eq:silp_primal_N} is given by:
\begin{equation}\label{eq:silp_dual_N}
\mu_N^*( \e, y(0)) \BYDEF \sup_{\psi \in D_N} \e \psi(y(0)), 
\end{equation}
subject to the constraint
\begin{equation}\label{eq:silp_dual_con}
c(y,u)+(1-\e)\sum_{s \in S}\psi(f(y,u,s))-\psi(y) \ge 0, \quad \forall (y,u) \in G,
\end{equation}
where $D_N$ is the finite-dimensional subspace of $C_w(Y)$ spanned by the first $N$ basis functions:
\begin{equation}\label{eq:DN_def}
D_N \BYDEF \left\{ \psi \in C_w(Y) \mid \psi(y) = \sum_{i=1}^N v_i \ph_i(y); \ v_i \in \mathbb{R} \right\}.
\end{equation}
Let $\mathcal{R}_{y(0)}$ denote the reachable set from the initial state $y(0)$ under all admissible control plans, defined as:
$$
\mathcal{R}_{y(0)} \BYDEF \{ y \in Y \mid y = y^{\pi, y(0)}(t) \ \textnormal{for some } \pi \in \tilde{\Pi}, \ \ t \ge 0, \textnormal{ and some observation history } s(\cdot)\}.
$$

\begin{assumption}\label{as:non_empty_reachability}
    For a given initial state $y(0)\neq 0$, we assume that
    \begin{equation}\label{eq:controllability_assumption}
        \{\ph_i\}_{i=1}^N \textnormal{ are linearly independent
        on } \mathcal{R}_{y(0)}, \quad \forall N\geq 1.
    \end{equation}
\end{assumption}


\begin{remark}
    A sufficient condition for \Cref{as:non_empty_reachability}
    is that $\mathrm{cl}(\mathcal{R}_{y(0)})$ has a non-empty
    interior (see \cite[Proposition~5]{gaitsgory2017linear}).
\end{remark}

\begin{proposition}\label{prop:soln_existence}
    Let \Cref{as:non_empty_reachability} hold. Then, for any $N \ge 1$:
    \begin{enumerate}[label=(\roman*)]
        \item Any maximizing sequence of coefficient vectors $\{v_k\}_{k=1}^\infty \subset \mathbb{R}^N$ for the dual problem \eqref{eq:silp_dual_N} is bounded.
        \item An optimal solution to the dual problem \eqref{eq:silp_dual_N} exists.
    \end{enumerate}
\end{proposition}

\begin{proof}
    The feasible set of \eqref{eq:silp_dual_N} is nonempty. Take for example
    $\psi=-\frac{\|c\|_w}{\e}w$, which belongs to $D_N$
    and satisfies \eqref{eq:silp_dual_con}:
    by \eqref{eq:pomdp_lyapunov}, we have
    \begin{align*}
    c(y,u)+(1-\e)\sum_{s\in S}\psi(f(y,u,s))-\psi(y)
    &=c(y,u)+\|c\|_w w(y) \geq 0,
    \end{align*}
    for all $(y,u)\in G$.
    Hence, $\psi$ satisfies \eqref{eq:silp_dual_con}. By weak duality, we also have 
    $$\mu_N^*(\e,y(0))\leq c_N^*(\e,y(0))<\infty.$$
    Let us consider a maximizing sequence in the problem $\mu_N^*(\e, y(0))$, that is, for $k = 1, 2, \dots$, let $v_k = (v_{k,1}, \dots, v_{k,N})^T \in \mathbb{R}^N$ be such that the function
    $$
    \psi_k(y) \BYDEF \sum_{i=1}^N v_{k,i} \varphi_i(y)
    $$
    satisfies the inequality
    \begin{equation}\label{eq:dual_attainment_1}
    c(y,u)+(1-\e)\sum_{s \in S}\psi_k(f(y,u,s))-\psi_k(y) \ge 0 \quad \forall (y,u) \in G,
    \end{equation}
    and we have
    \begin{equation}\label{eq:dual_attainment_2}
    \lim_{k\to\infty}\e\psi_k(y(0))=\mu_N^*(\e,y(0)).
    \end{equation}
    We will show that the sequence $\{v_k\}_{k=1}^\infty$ is bounded and, therefore, has a convergent subsequence. Assume to the contrary that there exists a subsequence $\{v_{k'}\}$ such that
    $$
    \lim_{k' \to \infty} \|v_{k'}\|_2 = \infty, \quad \lim_{k' \to \infty} \frac{v_{k'}}{\|v_{k'}\|_2} \BYDEF \tilde{v}, \quad \|\tilde{v}\|_2 = 1.
    $$
    Dividing \eqref{eq:dual_attainment_1} by
    $\|v_{k'}\|_2$, passing to the limit along the
    subsequence $\{k'\}$ and using
    \eqref{eq:dual_attainment_2}, we obtain
    \begin{equation}\label{eq:dual_attainment_3}
    (1-\e)\sum_{s \in S}\tilde{\psi}(f(y,u,s))-\tilde{\psi}(y) \ge 0 \quad \forall (y,u) \in G,
    \end{equation}
    and 
    \begin{equation}\label{eq:dual_attainment_4}
    -\e \tilde{\psi}(y(0)) \le 0,
    \end{equation}
    where
    $$
    \tilde{\psi}(y) \BYDEF \sum_{i=1}^N \tilde{v}_i \ph_i(y).
    $$
    We verify now that condition \eqref{eq:controllability_assumption} and \eqref{eq:dual_attainment_3} - \eqref{eq:dual_attainment_4} imply that $\tilde{\psi} = 0$, thereby contradicting the linear independence of the polynomial basis $\{\ph_i\}_{i=1}^N$. Let $\l \in \Lambda_\e(y(0))$ be arbitrary and define $q(y,u) \BYDEF (1-\e)\sum_{s \in S}\tilde{\psi}(f(y,u,s)) - \tilde{\psi}(y)$. From \eqref{eq:dual_attainment_3}, we have 
    $$q(y,u) \ge 0 \quad \forall (y,u) \in G.$$
    By \Cref{thm:main_idlp}, $\l \in W(\e, y(0))$. Hence, since $\tilde{\psi} \in C_w(Y)$, we have
    $$
    \apply{\l}{-q} = \e \tilde{\psi}(y(0)).
    $$
    Since $\l$ is positive and $-q \le 0$, we have 
    $$\e \tilde{\psi}(y(0)) = \apply{\l}{-q} \le 0.$$ 
    The above combined with \eqref{eq:dual_attainment_4} implies $\e \tilde{\psi}(y(0)) = 0$.
    Furthermore, by definition of the occupational functional, 
    \begin{align*}
    \apply{\l}{q} &= \e \sum_{t=0}^{\infty} (1-\e)^t \sum_{s(1),\ldots,s(t)}  q(y^{\pi, y(0)}(t), u^{\pi, y(0)}(t)) \\
    &= -\e \tilde{\psi}(y(0)) = 0.
    \end{align*}
    As this is a sum of non-negative terms, each term must be zero. Since this holds for an arbitrary control plan $\pi$, we have that $q(y,u)=0$ for any $(y,u)$ on any trajectory with initial condition $y(0)$. Thus, for all $y\in\mathcal{R}_{y(0)}$ and $u \in \tilde{\cl U}(y)$,
    \begin{equation}\label{eq:bellman_on_reachable}
    \tilde{\psi}(y) = (1-\e)\sum_{s \in S}\tilde{\psi}(f(y,u,s)).
    \end{equation}
    We now show that $\tilde{\psi}=0$ on
    $\mathcal{R}_{y(0)}$. Define
    $$
    \|\tilde{\psi}\|_{w,\mathcal{R}_{y(0)}}
    \BYDEF
    \sup_{y\in\mathcal{R}_{y(0)},\,w(y)\neq 0}
    \frac{|\tilde{\psi}(y)|}{w(y)}.
    $$
    Since $f(y,u,s)\in\mathcal{R}_{y(0)}$ for all
    $y\in\mathcal{R}_{y(0)}$, $u\in\tilde{\cl U}(y)$
    and $s\in S$, it follows from
    \eqref{eq:bellman_on_reachable} and     \eqref{eq:pomdp_lyapunov} that
    $$
    |\tilde{\psi}(y)|
    \leq (1-\e)
    \|\tilde{\psi}\|_{w,\mathcal{R}_{y(0)}}w(y).
    $$
    Consequently,
    $$
    \|\tilde{\psi}\|_{w,\mathcal{R}_{y(0)}}
    \leq (1-\e)
    \|\tilde{\psi}\|_{w,\mathcal{R}_{y(0)}}.
    $$
    Since $\e\in(0,1)$, we conclude that
    $\tilde{\psi}=0$ on $\mathcal{R}_{y(0)}$.

    Since $\tilde{\psi}(y)=0$ for all
    $y\in\mathcal{R}_{y(0)}$, the linear independence
    condition \eqref{eq:controllability_assumption}
    implies that $\tilde{v}=0$.
    This contradicts that $\|\tilde{v}\|=1$.
    Thus, the sequence $\{v_k\}$ must be bounded.
    

    Hence, $\{v_k\}$ admits a convergent subsequence
    with limit $v^*$.
    Passing to the limit in
    \eqref{eq:dual_attainment_1} and
    \eqref{eq:dual_attainment_2}, we conclude that
    $$
    \psi^*(y)\BYDEF\sum_{i=1}^N v_i^*\ph_i(y)
    $$
    is an optimal solution of
    \eqref{eq:silp_dual_N}.
\end{proof}
We verify that strong duality holds between \eqref{eq:silp_primal_N} and \eqref{eq:silp_dual_N}:
\begin{lemma}\label{lem:strong_duality_silp}
    The optimal value of problem \eqref{eq:silp_primal_N} is equal to the optimal value of problem \eqref{eq:silp_dual_N}. That is,
    $$
    c_N^*(\e, y(0)) = \mu_N^*(\e, y(0)).
    $$
\end{lemma}
\begin{proof}
    First, we establish weak duality: $c_N^*(\e, y(0)) \ge \mu_N^*(\e, y(0))$. For any feasible $\l \in W_N(\e, y(0))$ and $\psi \in D_N$, the dual constraint \eqref{eq:silp_dual_con} gives
    $$
    c(y,u) \ge \psi(y) - (1-\e)\sum_{s \in S} \psi(f(y,u,s)).
    $$
    Applying the positive functional $\l$ and using the primal constraint \eqref{eq:silp_con_N} yields:
    \begin{equation}\label{eq:weak_duality_N}
    \apply{\l}{c} \ge \apply{\l}{\psi(y) - (1-\e)\sum_{s \in S} \psi(f(y,u,s))} = \e \psi(y(0)).
    \end{equation}
    Taking the infimum over all feasible $\l$ and the supremum over all feasible $\psi$ establishes the inequality.
    
    To prove the reverse inequality, we use a convex separation argument. Define the set $\hat{Q} \subset \mathbb{R} \times \mathbb{R}^N$ by
    $$
    \hat{Q} \BYDEF \bigg\{ \left( \apply{\l}{c}, \apply{\l}{x_1}, \dots, \apply{\l}{x_N} \right) \mid \l \in C_{w,+}(G)^* \bigg\},
    $$
    where $x_i(y,u) \BYDEF \ph_i(y) - (1-\e)\sum_{s \in S}\ph_i(f(y,u,s))$. 
    
    The set $\hat{Q}$ is a convex cone. We now show that
    $\hat{Q}$ is closed. Let $\{\l_k\}_{k=1}^\infty
    \subset C_{w,+}(G)^*$ be such that
    $$
    \lim_{k\to\infty}
    \left(\apply{\l_k}{c},\apply{\l_k}{x_1},\dots,
    \apply{\l_k}{x_N}\right)=(\theta,x).
    $$
    Since $x_1=\e w$, we have
    $$
    \|\l_k\|_w=\apply{\l_k}{w}
    =\frac{1}{\e}\apply{\l_k}{x_1}.
    $$
    By convergence of $\{\apply{\l_k}{x_1}\}_{k=1}^\infty$,
    there exists $M>0$ such that $\|\l_k\|_w\leq M$
    for all $k$. By the Banach--Alaoglu theorem and
    weak$^*$ closedness of the positive cone, the set
    $$
    B_M=\{\l\in C_{w,+}(G)^*\mid \|\l\|_w\leq M\}
    $$
    is weak$^*$ compact. Since $B_M$ is weak$^*$ compact and
    $c,x_1,\dots,x_N\in C_w(G)$, the set
    $$
    \left\{
    \left(\apply{\l}{c},\apply{\l}{x_1},\dots,
    \apply{\l}{x_N}\right)\mid\l\in B_M
    \right\}
    $$
    is compact and, hence, closed in $\mathbb{R}^{N+1}$.
    Since $\l_k\in B_M$ for all $k$, there exists
    $\l\in B_M$ such that
    $$
    (\theta,x)=
    \left(\apply{\l}{c},\apply{\l}{x_1},\dots,
    \apply{\l}{x_N}\right).
    $$
    Thus, $(\theta,x)\in\hat{Q}$, which proves that
    $\hat{Q}$ is closed.

   Let $x_0 \BYDEF (\e\ph_1(y(0)), \dots, \e\ph_N(y(0)))^T$.
    It follows from the definition of $c_N^*(\e,y(0))$
    that, for any $\delta>0$, the point
    $(c_N^*(\e,y(0))-\delta,x_0)$ does not belong to $\hat{Q}$.
    By the Hahn-Banach separation theorem, there exists
    $(v_0,v)\in\mathbb{R}\times\mathbb{R}^N$ such that
    \begin{equation}\label{eq:separation_duality_proof}
    v_0(c_N^*(\e,y(0))-\delta)
    +\sum_{i=1}^N v_i\e\ph_i(y(0))
    <0\leq
    \inf_{(\theta,x)\in\hat{Q}}
    \Big\{v_0\theta+\sum_{i=1}^N v_i x_i\Big\},
    \end{equation}
    where the $0$ in the middle of the inequality follows
    from the fact that $\hat{Q}$ is a cone.
    Since $(c_N^*(\e,y(0)),x_0)\in\hat{Q}$, it follows
    from \eqref{eq:separation_duality_proof} that
    $$
    v_0(c_N^*(\e,y(0))-\delta)
    +\sum_{i=1}^N v_i\e\ph_i(y(0))
    <
    v_0c_N^*(\e,y(0))
    +\sum_{i=1}^N v_i\e\ph_i(y(0)),
    $$
    which implies that $v_0\delta>0$.
    Thus, $v_0>0$ and, without loss of generality, we can
    assume that $v_0=1$.
    
    Let $\psi(y)\BYDEF-\sum_{i=1}^N v_i\ph_i(y)$.
    By the second inequality in \eqref{eq:separation_duality_proof},
    we have
    $$
    \apply{\l}{c(y,u)+(1-\e)\sum_{s\in S}\psi(f(y,u,s))
    -\psi(y)}\geq 0
    \quad \forall \l\in C_{w,+}(G)^*.
    $$
    This implies that
    $$
    c(y,u)+(1-\e)\sum_{s\in S}\psi(f(y,u,s))-\psi(y)
    \geq 0 \quad \forall (y,u)\in G.
    $$
    Hence, $\psi$ is feasible in \eqref{eq:silp_dual_N}.
    From the first inequality in \eqref{eq:separation_duality_proof},
    it follows that
    $$
    c_N^*(\e,y(0))-\delta
    <-\sum_{i=1}^N v_i\e\ph_i(y(0))
    =\e\psi(y(0))\leq\mu_N^*(\e,y(0)).
    $$
    Since $\delta>0$ is arbitrary, we obtain
    $c_N^*(\e,y(0))\leq\mu_N^*(\e,y(0))$, which,
    along with \eqref{eq:weak_duality_N}, completes the proof.
\end{proof}
Motivated by \Cref{thm:feedback_idlp}, let $u^N$
be a Borel measurable selection satisfying
\begin{equation}\label{eq:uN_recursion}
u^N(y) \in \underset{u \in \tilde{\cl U}(y)}{\operatorname{argmin}} \Big\{ c(y,u) + (1-\e) \sum_{s \in S}\psi^N(f(y,u,s)) \Big\},
\end{equation}
where $\psi^N$ is an optimal solution to the dual to the semi-infinite program $c^*_N(\e, y(0))$. Denote by $y^N$ the solution of the system
$$
y^N(t+1) = f(y^N(t), u^N(y^N(t)), s(t+1))
$$
that satisfies the initial condition $y^N(0) = y(0)$.

To ensure that the $\operatorname{argmin}$ operators in the policy definition are well-behaved, and that the resulting approximate trajectories converge, we present the following sufficient conditions, adapted from the deterministic setting considered in \cite{gaitsgory2017linear}:
\begin{assumption}\label{as:feedback_silp}
    The following conditions hold:
    \begin{enumerate}[label=(\roman*)]
        \item There exists an optimal control plan $\bar{\pi}$ with corresponding trajectory $(y^{\bar{\pi}, y(0)}(t), u^{\bar{\pi}, y(0)}(t))$.
        \item For any observation history $s(\cdot)$ such that
        $w(y^{\bar{\pi},y(0)}(t))>0$ for all $t\geq 0$,
        and for any $t=0,1,\dots$, there exists an open ball
        $Q_t$ centered at $y^{\bar{\pi},y(0)}(t)$ such that
        the minimizer $u^N(y)$ in the right-hand side of
        \eqref{eq:uN_recursion} is uniquely defined for
        $y\in Q_t\cap Y$.
        \item $u^N(\cdot)$ is Lipschitz continuous on $Q_t\cap Y$ with Lipschitz constant independent of $N$ and $t$.
        \item $f(y,u,s)$ and $c(y,u)$ are Lipschitz continuous in $y$ and $u$.
        \item The optimal solution $\l^*$ of problem \eqref{eq:idlp_primal_weighted} is unique.
    \end{enumerate}
\end{assumption}

\begin{theorem}\label{thm:feedback_silp}
    Let \Cref{as:non_empty_reachability} and
    \Cref{as:feedback_silp} hold.
    Then, for any observation history $s(\cdot)$ such that
    $w(y^{\bar{\pi},y(0)}(t))>0$ for all $t\geq 0$,
    the following pathwise convergence holds for every fixed $t\geq 0$:
    \begin{equation}\label{eq:feedback_silp}
        \begin{aligned}
            &\lim_{N \to \infty} u^N(y^N(t)) = u^{\bar{\pi}, y(0)}(t), \\
            &\lim_{N \to \infty} y^N(t) = y^{\bar{\pi}, y(0)}(t),
        \end{aligned}
    \end{equation}
    where $(y^N(t), u^N(y^N(t)))$ is the trajectory generated by the control in \eqref{eq:uN_recursion}.
\end{theorem}
\begin{proof}
See \Cref{app:silp_convergence}.
\end{proof} 
 \subsection{Moment-SoS hierarchy ($\ell$-relaxation)}\label{sec:gmp_mom_sos}
While the $N$-th order SILP \eqref{eq:silp_primal_N} reduces the constraint space to finite dimensions, optimizing over the infinite-dimensional cone of positive linear functionals $C_{w,+}(G)^*$ remains computationally intractable. We now assume $G$ is a basic semialgebraic set, and that $U \subset \mathbb{R}^{n_u}$ for some $n_u$ finite. 
Let
$$
G = \{ (y,u) \in \mathbb{R}^{n+1+n_u} \mid g_j(y,u) \ge 0, \quad j = 1, \ldots, J \},
$$
for some finite $J$. 
To construct the Moment-SoS hierarchy, we first rewrite the $N$-th order SILP \eqref{eq:silp_primal_N} explicitly as a generalized moment problem (GMP):
\begin{equation}\label{eq:gmp_problem_functional}
\begin{aligned}
\pop_N(\e, y(0)) &= \inf_{\lambda \in C_{w,+}(G)^*} \quad  \apply{\lambda}{c} \\
&\text{s.t.} \quad  \apply{\lambda}{h_i} = t_i, \quad i=1, \dots,  N,
\end{aligned}
\end{equation}
where
\begin{align*}
h_i(y,u) &\BYDEF (\mathcal{L}\phi_i)(y,u) = \phi_i(y) - (1-\e)\sum_{s \in S} \phi_i(f(y,u,s)), \\
t_i &\BYDEF \e \phi_i(y(0)).
\end{align*}
Note that the functional space involved is
$C_{w,+}(G)^*$ rather than the standard space
of finite Borel measures. Formally evaluating
the occupational functional at the constant $1$ yields
$$
\e\sum_{t=0}^{\infty}(1-\e)^t|S|^t,
$$
which diverges when $(1-\e)|S|\geq 1$.
However, by \Cref{lem:operator_norm_equivalence},
every feasible functional satisfies
$$
\|\lambda\|_w=\apply{\lambda}{w}=w(y(0)).
$$
The truncated pseudo-moment sequence is
$$
\mathbf{m} = (\mathbf{m}_\alpha)_{|\alpha|\le 2\ell}.
$$
Each component is formally associated with the moment
$$
\mathbf{m}_\alpha = \langle \lambda, (y,u)^\alpha \rangle,
$$
where $\alpha = (\alpha_y,\alpha_u) \in
\mathbb{N}^{n+1}\times\mathbb{N}^{n_u}$ and
$$
(y,u)^\alpha \BYDEF
\prod_{i=0}^{n} y_i^{\alpha_{y,i}}
\prod_{j=1}^{n_u} u_j^{\alpha_{u,j}}.
$$
The above pairing is well-defined whenever $|\alpha_y|\geq 1$. For $|\alpha_y|=0$, the pseudo-moments are auxiliary variables of the semidefinite relaxation.
We define the Riesz linear functional $L_{\mathbf{m}}$ on polynomials $q(y,u)=\sum_\alpha q_\alpha(y,u)^\alpha$ of degree at most $2\ell$ by $$
L_{\mathbf{m}}(q)\BYDEF\sum_\alpha q_\alpha\mathbf{m}_\alpha,
$$
where $q_\alpha$ are the coefficients of $q$.

Let $\ell$ be chosen sufficiently large such that
$$
2\ell\geq\max\left\{
\deg(c),
\max_{1\leq i\leq N}\deg(h_i),
\max_{1\leq j\leq J}\deg(g_j)
\right\}.
$$
Replacing $\lambda$ with the Riesz functional $L_{\mathbf{m}}$, the degree-$\ell$ Moment-SoS relaxation is formulated as follows:
\begin{equation}\label{eq:mom_problem_functional}
\begin{aligned}
\pop_{N,\ell}(\e, y(0)) \BYDEF \inf_{\mathbf{m}} \quad & L_{\mathbf{m}}(c) \\
\text{s.t.} \quad & L_{\mathbf{m}}(h_i) = t_i, \quad i=1, \dots,  N,\\
& L_{\mathbf{m}}(w) = w(y(0)), \\
& M_\ell(\mathbf{m}) \succeq 0,\\
& M_{\ell - d_j}(g_j\mathbf{m}) \succeq 0, \quad  j=1,\ldots,J,
\end{aligned}
\end{equation}
where $d_j \BYDEF \lceil \deg(g_j)/2 \rceil$. The matrices $M_\ell(\mathbf{m})$ and $M_{\ell - d_j}(g_j\mathbf{m})$ are the moment matrix and localizing matrices, respectively. The positive semi-definite constraints on the moment and localizing matrices arise from the identities
$$
q^T M_\ell(\mathbf{m})q
=L_{\mathbf{m}}(q^2)\geq 0,
$$
$$
q^T M_{\ell-d_j}(g_j\mathbf{m})q
=L_{\mathbf{m}}(q^2g_j)\geq 0,
$$
for every polynomial $q$ of appropriate degree. The first family of constraints enforces positivity of the functional on squares, while the second incorporates the support constraints $g_j\ge 0$ defining $G$.

\begin{assumption}\label{as:archimedean}
The following conditions hold:
\begin{enumerate}
    \item $G=Y\times U$.
    \item The defining polynomials $\{g_j\}_{j=1}^J$
    include the non-negativity constraints $y_i\geq 0$.
    We additionally impose the redundant constraints
    $y_i g_j(y,u)\geq 0$ for $i=0,\dots,n$ and
    $j=1,\dots,J$.
    \item The quadratic module generated by
    $\{g_j\}_{j=1}^J$ contains a polynomial of the form
    $R^2-\|y\|_2^2-\|u\|_2^2$, where $R>0$.
\end{enumerate}
\end{assumption}
Under \Cref{as:archimedean}, we augment the relaxation \eqref{eq:mom_problem_functional} with the localizing constraints
\begin{equation}\label{eq:mom_problem_augmented}
\color{black}
M_{\ell-\tilde d_j}(y_i g_j\mathbf{m}) \succeq 0, \quad i=0,\dots,n,\quad j=1,\ldots,J,
\end{equation}
where $\tilde d_j \BYDEF \lceil (\deg(g_j)+1)/2 \rceil$ and {\color{black} $\ell$ satisfies} $\ell\geq\max_{1\leq j\leq J}\tilde d_j$. We retain the notation $\pop_{N,\ell}(\e,y(0))$ for the augmented relaxation.

\begin{theorem}\label{thm:mom_sos_convergence}
    Let \Cref{as:archimedean} and \Cref{as:non_empty_reachability} hold. Let $c_N^*$ be the optimal value of the $N$-th order SILP \eqref{eq:silp_primal_N}, and let $\pop_{N,\ell}(\e,y(0))$ be the optimal value of its {\color{black} augmented degree-$\ell$ Moment-SoS relaxation \eqref{eq:mom_problem_functional} with \eqref{eq:mom_problem_augmented}. Then, for each fixed $N$,}
    $$
    \lim_{\ell\to\infty}\pop_{N,\ell}(\e,y(0))
    =c_N^*(\e,y(0)).
    $$
    {\color{black} Hence, by \Cref{prop:N-approx-con}(ii),
    $$
    \lim_{N\to\infty}\lim_{\ell\to\infty}\pop_{N,\ell}(\e,y(0)) = \norm{y(0)}_1 h_\e(b(0)).
    $$
    }
\end{theorem}
\begin{proof}
The bound $\limsup_{\ell \to \infty}
\pop_{N,\ell}(\e,y(0)) \le c_N^*(\e,y(0))$
is established by approximating the SILP optimal value by finite positive measures satisfying the equality constraints, using \Cref{as:non_empty_reachability}. To establish $\liminf_{\ell \to \infty} \pop_{N,\ell}(\e, y(0)) \ge c_N^*(\e, y(0))$, Putinar's Positivstellensatz yields uniform bounds and a Riesz functional. The latter's measure representation, combined with a first-order expansion of the dual slack at $y=0$, shows that every feasible dual slack has nonnegative value. Since this holds for every feasible dual vector, the limiting functional lower-bounds the SILP dual optimum $c_N^*$, giving $\pop_{N,\ell}(\e, y(0)) \to c_N^*(\e, y(0))$. The full proof is provided in \Cref{sec:proof_mom_sos_convergence}.
\end{proof}

\section{Numerical Examples}\label{sec:examples}
The time-discounted control problem $h_\e(\cdot)$ is addressed through a two-level approximation scheme. 
First, truncating the infinite constraint set in \eqref{eq:idlp_primal_weighted} to $N$ polynomial test functions yields the SILP \eqref{eq:silp_primal_N}, {\color{black} whose value $c_N^*$ converges to $w(y(0))h_\e(b(0))$ as $N \to \infty$} (\Cref{prop:N-approx-con}).  
Second, for fixed $N$, the SILP is solved via {\color{black} augmented Moment-SoS relaxations \eqref{eq:mom_problem_functional} with \eqref{eq:mom_problem_augmented}} of degree $\ell$ (corresponding to maximum moment degree $2\ell$), {\color{black} whose exact optimal values provide lower bounds on $c_N^*$. Computed values are subject to numerical solver tolerances.}  
{\color{black} We solve the resulting SDP for different values of $N$ and $\ell$ for the Two-Armed Bandit and the Tiger problem.}

All relaxations are implemented in \texttt{Julia} using the \texttt{MomentPolynomialOpt.jl} package and solved with \texttt{MOSEK} (version 11.0.1) on a machine with 16GB of RAM and an Intel Xeon W2104 (3.2GHz) processor.

We compare the SDP values and the extracted feedback policies with the results of value iteration (VI) on a belief grid of resolution $10^{-3}$. In both examples $w(y(0))=1$. In practice, we use the dual polynomial $\psi_{N,\ell}$ obtained from the SDP instead of $\psi^N$ in \eqref{eq:uN_recursion}, evaluating at the normalized belief state.

\subsection{The Two-Armed Bandit Problem}\label{sec:bandit}
The state, action, and observation spaces are given by 
$$X = S = \{0, 1\}, \ \ U = [0,1].$$
The hidden state $x \in \{0,1\}$ indicates that arm $x$ is the ``good" arm, having a higher success probability $p_0 > p_1$. The quality of the arms does not change over time, that is, the hidden state transitions are static: 
$$P(u) = I.$$
An observation $s=0$ indicates success. 
The continuous control $u \in [0,1]$ represents the probability of choosing arm $1$ (and $1-u$ the probability of choosing arm $0$). The resulting observation model interpolates linearly between the discrete outcomes. Specifically, the observation matrix $B_{js}(u) = P(s|x=j,u)$ for $j \in \{0,1\}$ is defined as:
\begin{equation*}
\begin{split}
B_{js}(u) &= \big((1-u)(1-j) + uj\big) [s+(1-2s)p_0] + \big(u(1-j) + (1-u)j\big) [s+(1-2s)p_1],
\end{split}
\end{equation*}
which encodes the interpolation of the observation probabilities:
$$
B_{js}(u) = \begin{cases}
    u p_1 + (1-u) p_0 & \textnormal{when } j=0, s=0 \textnormal{ (success prob. if arm 0 is better)}, \\
    u (1-p_1) + (1-u) (1-p_0) & \textnormal{when } j=0, s=1 \textnormal{ (failure prob. if arm 0 is better)}, \\
    u p_0 + (1-u) p_1 & \textnormal{when } j=1, s=0 \textnormal{ (success prob. if arm 1 is better)}, \\
    u (1-p_0) + (1-u) (1-p_1) & \textnormal{when } j=1, s=1 \textnormal{ (failure prob. if arm 1 is better)}.
\end{cases} 
$$
These polynomials form the diagonal of $B_s(u)$, making the dynamics function $f(y,u,s)=B_s(u)y$ polynomial. The immediate cost represents the negative reward and is also expressible as a polynomial in $u$:
$$
c(y,u) = -y_0(up_1 + (1-u)p_0) - y_1(up_0 + (1-u)p_1),
$$
which interpolates between a cost of $-p_0$ when the good arm is pulled and $-p_1$ otherwise.

\begin{figure}
    \centering
    \begin{minipage}[c]{0.48\textwidth}
        \centering
        \includegraphics[width=\linewidth]{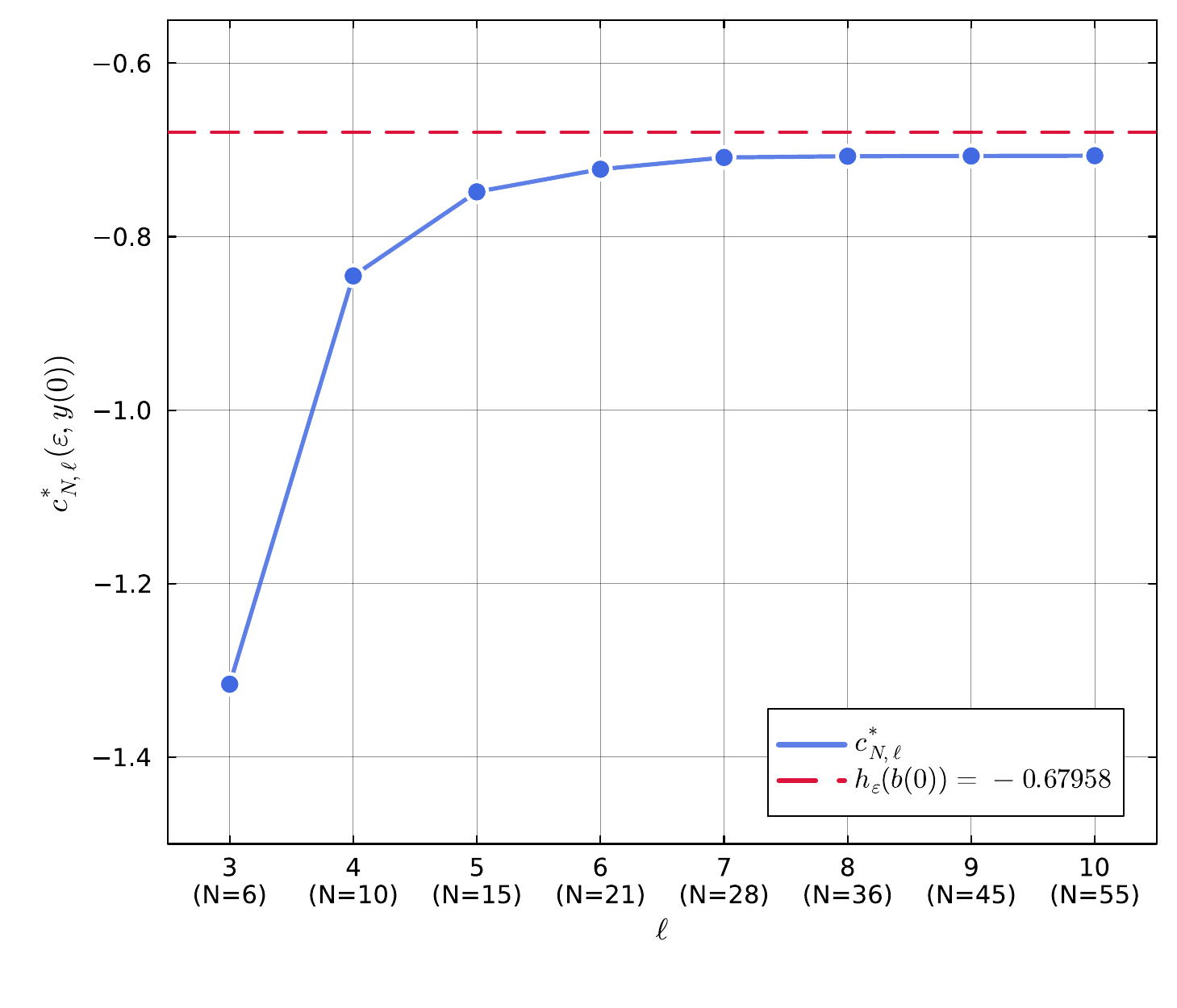}
    \end{minipage}%
    \hfill
    \begin{minipage}[c]{0.48\textwidth}
        \centering
        \includegraphics[width=\linewidth]{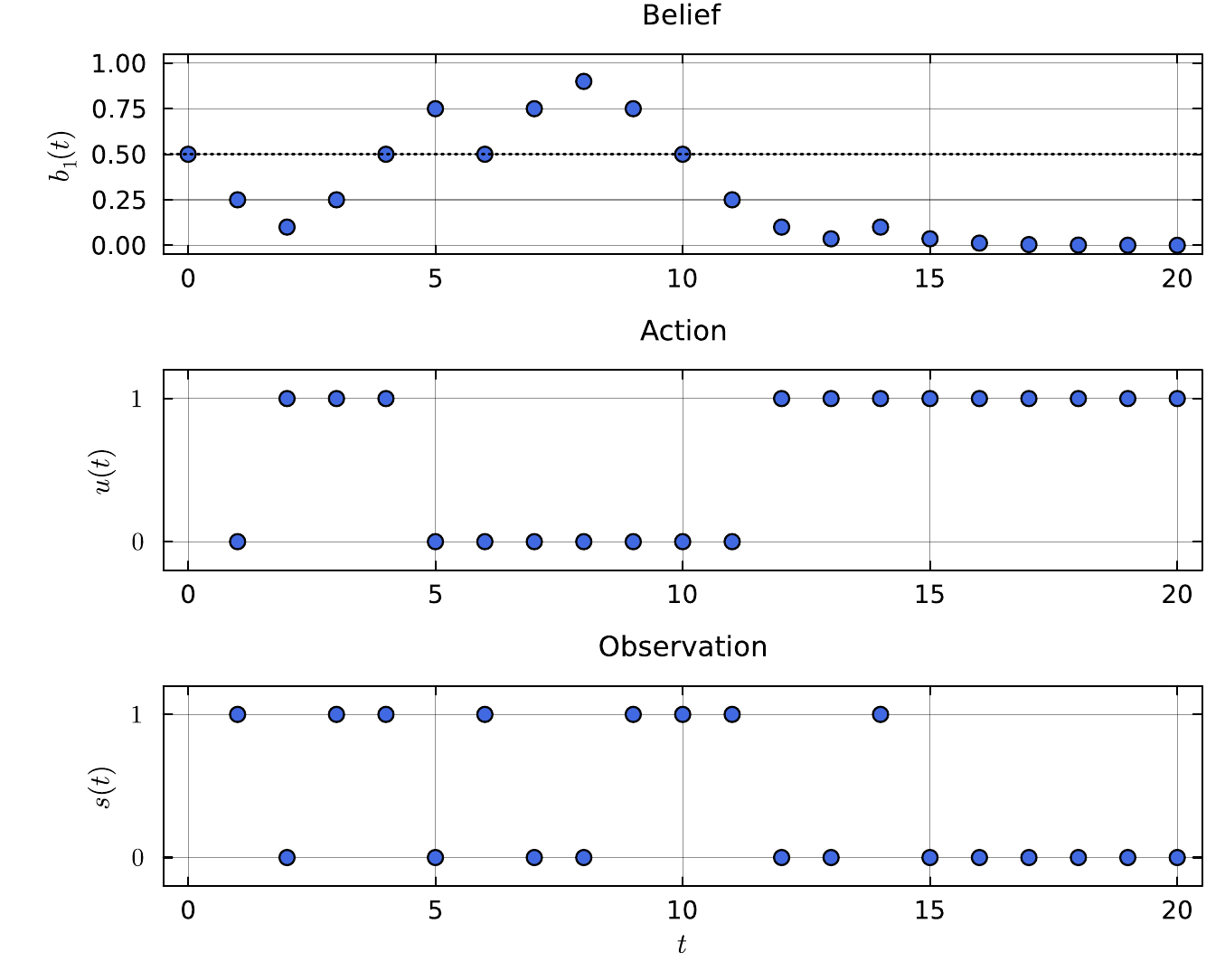}
    \end{minipage}
    
    \vspace{4pt} 
    
    \begin{minipage}{0.48\textwidth}
        \subcaption{Two-level hierarchy convergence $c_{N,\ell}^*$.}
        \label{fig:bandit_convergence}
    \end{minipage}%
    \hfill
    \begin{minipage}{0.48\textwidth}
        \subcaption{Closed-loop policy simulation.}
        \label{fig:bandit_policy}
    \end{minipage}

    \caption{Two-armed bandit: (a) {\color{black} Computed Moment-SoS values across relaxation orders $\ell$ and basis sizes $N$, compared with $h_\epsilon(b(0))\approx -0.67958$ (obtained via value iteration).} (b) Closed-loop simulation under the policy {\color{black} $u^{55,10}(b)$ defined in \eqref{eq:uN_recursion}}. Top: Belief $b_1(t)$. Middle: Executed control {\color{black} $u(t) \in \{0,1\}$}. Bottom: Observation sequence $s(t)$. {\color{black} Along the simulated trajectory, the extracted policy agrees with the optimal myopic strategy, selecting $u=0$ when $y_0\ge y_1$, and $u=1$ when $y_1>y_0$.}}
    \label{fig:bandit_combined}
\end{figure}

With this polynomial cost-dynamics pair, the problem can be formulated as a GMP \eqref{eq:gmp_problem_functional}. 
We generate the following test functions:
$$
\phi_i(y) = w(y) y_0^{\alpha_{i,1}} y_1^{\alpha_{i,2}} = (y_0 + y_1) y_0^{\alpha_{i,1}} y_1^{\alpha_{i,2}},
$$
where $\alpha(i) = (\alpha_{i,1}, \alpha_{i,2})$ enumerates the multi-indices such that $|\alpha(i)| = \alpha_{i,1} + \alpha_{i,2} \le d$. Because $y$ has $2$ components, this yields a total of $N = \binom{d+2}{2}$ test functions for a given degree $d$. 
The GMP \eqref{eq:gmp_problem_functional} takes the form:
\begin{equation}\label{eq:bandit_gmp}
\begin{aligned}
\pop_{N}(\e, y(0)) \BYDEF \inf_{\lambda \in C_{w,+}(G)^*} \quad & \Big\langle \lambda, \ -y_0\big(up_1 + (1-u)p_0\big) 
- y_1\big(up_0 + (1-u)p_1\big) \Big\rangle, \\
\text{s.t.} \quad & \apply{\lambda}{h_i} = t_i, \quad i = 1, \dots, N.
\end{aligned}
\end{equation}
Since the matrix $B_s(u)$ is diagonal, the components of $f(y,u,s)$ (see \eqref{eq:pomdp_dyn_unnorm}) are simply $B_{0s}(u)y_0$ and $B_{1s}(u)y_1$. Thus,
\begin{align*}
h_i(y,u) &= (y_0 + y_1)y_0^{\alpha_{i,1}} y_1^{\alpha_{i,2}}  - (1-\e)\sum_{s \in \{0,1\}} \Big( B_{0s}(u)y_0 + B_{1s}(u)y_1 \Big) \times \big(B_{0s}(u)y_0\big)^{\alpha_{i,1}} \big(B_{1s}(u)y_1\big)^{\alpha_{i,2}}.
\end{align*}
For $t_i$, we have
$$
t_i \BYDEF \e \phi_i(y(0)).  
$$
We formulate the {\color{black} augmented Moment-SoS relaxation \eqref{eq:mom_problem_functional} with \eqref{eq:mom_problem_augmented}} over the semialgebraic domain:
$$
G = \{(y,u)\in\mathbb{R}^3 \mid y_0(1-y_0)\geq 0,\ y_1(1-y_1)\geq 0,\ u(1-u)\geq 0,\ y_0\geq 0,\ y_1\geq 0,\ 1-y_0-y_1\geq 0\}.
$$
Setting $\e = 0.1$, $p_0 = 0.75$, and $p_1=0.25$, we construct the degree $\ell$ moment relaxation (corresponding to maximum moment degree $2\ell$). The Moment-SoS SDP (see {\color{black} \eqref{eq:mom_problem_functional} with \eqref{eq:mom_problem_augmented}}) is:
\begin{equation}\label{eq:bandit_sdp}
\begin{aligned}
\pop_{N,\ell}(\e,y(0)) \BYDEF \inf_{\mathbf{m}} \quad & L_{\mathbf{m}}\big(-y_0(0.25u+0.75(1-u))-y_1(0.75u+0.25(1-u))\big) \\
\text{s.t.} \quad & L_{\mathbf{m}}(h_i)=t_i, \quad i=1,\ldots,N,\\
& L_{\mathbf{m}}(y_0+y_1)=1,\\
& M_\ell(\mathbf{m})\succeq 0,\\
& M_{\ell-d_j}(g_j\mathbf{m})\succeq 0, \quad j=1,\ldots,6,\\
& M_{\ell-\tilde d_j}(y_i g_j\mathbf{m})\succeq 0, \quad i=0,1,\quad j=1,\ldots,6,
\end{aligned}
\end{equation}
where $\{g_j\}_{j=1}^6$ are the defining polynomials of $G$. Note that \Cref{as:archimedean} is satisfied.
This SDP is solved starting from the indifferent belief $b(0) = y(0) = [0.5, 0.5]^T$.
{\color{black} Under the constant control $u=0$, since $p_1=1-p_0$, the reachable set contains
\begin{equation}\label{eq:bandit_reachable_min}
y_{a,b}=\tfrac12(p_0^a p_1^b,p_1^a p_0^b)^T,\qquad a,b\in\mathbb{N}_0.
\end{equation}
The pairs $(p_0^i p_1^j,p_1^i p_0^j)$ are distinct for distinct multi-indices $(i,j)$, since their products and ratios determine $i+j$ and $i-j$, respectively. Applying Vandermonde independence in $a$ and then in $b$ shows that no nonzero polynomial vanishes on all these points. Thus \Cref{as:non_empty_reachability} holds.} \Cref{fig:bandit_convergence} displays the convergence in value with increasing relaxation order $\ell$ and constraint quantity $N$.

{\color{black} Solving the SDP yields a numerical dual polynomial $\psi_{N,\ell}$.} {\color{black} This polynomial is used to generate a closed-loop control policy via \eqref{eq:uN_recursion}, with the minimization restricted to $u\in\{0,1\}$.} \Cref{fig:bandit_policy} displays a simulation with $N=55$, $\ell=10$. {\color{black} Along the simulated trajectory, the obtained policy agrees with the optimal myopic strategy described in \cite{dynkin1979controlled}.}


\subsection{The Tiger Problem}\label{sec:tiger}

The state, control, and observation spaces are given by
$$
X = S = \{0, 1\}, \ \ U = \{0,1,2\}.
$$
The hidden state $x \in \{0, 1\}$ is the tiger's location, and the control $u \in \{0,1,2\}$ is to open door $0$, $1$, or listen. If a door is opened (i.e., $u \in \{0,1\}$), the state resets according to a uniform distribution. If listening (i.e., $u=2$), the state is unchanged. This is encoded in the polynomial matrix:
$$
P(u) = \begin{pmatrix}
		p_0(u) & p_1(u) \\
		p_1(u) & p_0(u)
	\end{pmatrix},
$$
where $p_0(u) = (u^2 - u + 2) / 4$ and $p_1(u) = (-u^2 + u + 2) / 4$. Note that this yields a matrix with entries $1/2$ when $u=0,1$, and the identity matrix when $u=2$. The observation probabilities $B_{js}(u)$ are defined to be uninformative for $u \in \{0,1\}$, and informative with reliability probability $p_r$ for $u=2$. This is represented by the following polynomial:
$$
B_{js}(u) = \left(\frac{(1-2j)(p_r - 0.5)(1-2s)}{2}\right)u(u-1) + 0.5,
$$
which encodes
$$
B_{js}(u) = \begin{cases}
    0.5 & \textnormal{when } u \in \{0, 1\}, \\
    p_r & \textnormal{when } u = 2 \textnormal{ and } j = s, \\
    1-p_r & \textnormal{when } u = 2 \textnormal{ and } j \neq s.
\end{cases} 
$$
That is, the observations are independent of the hidden state and uniformly distributed when a door is opened ($u \in \{0,1\}$). When listening ($u=2$), we correctly observe the door with the tiger ($j = s$) with probability $p_r$.

\begin{figure}
    \centering
    \begin{minipage}[c]{0.48\textwidth}
        \centering
        \includegraphics[width=\linewidth]{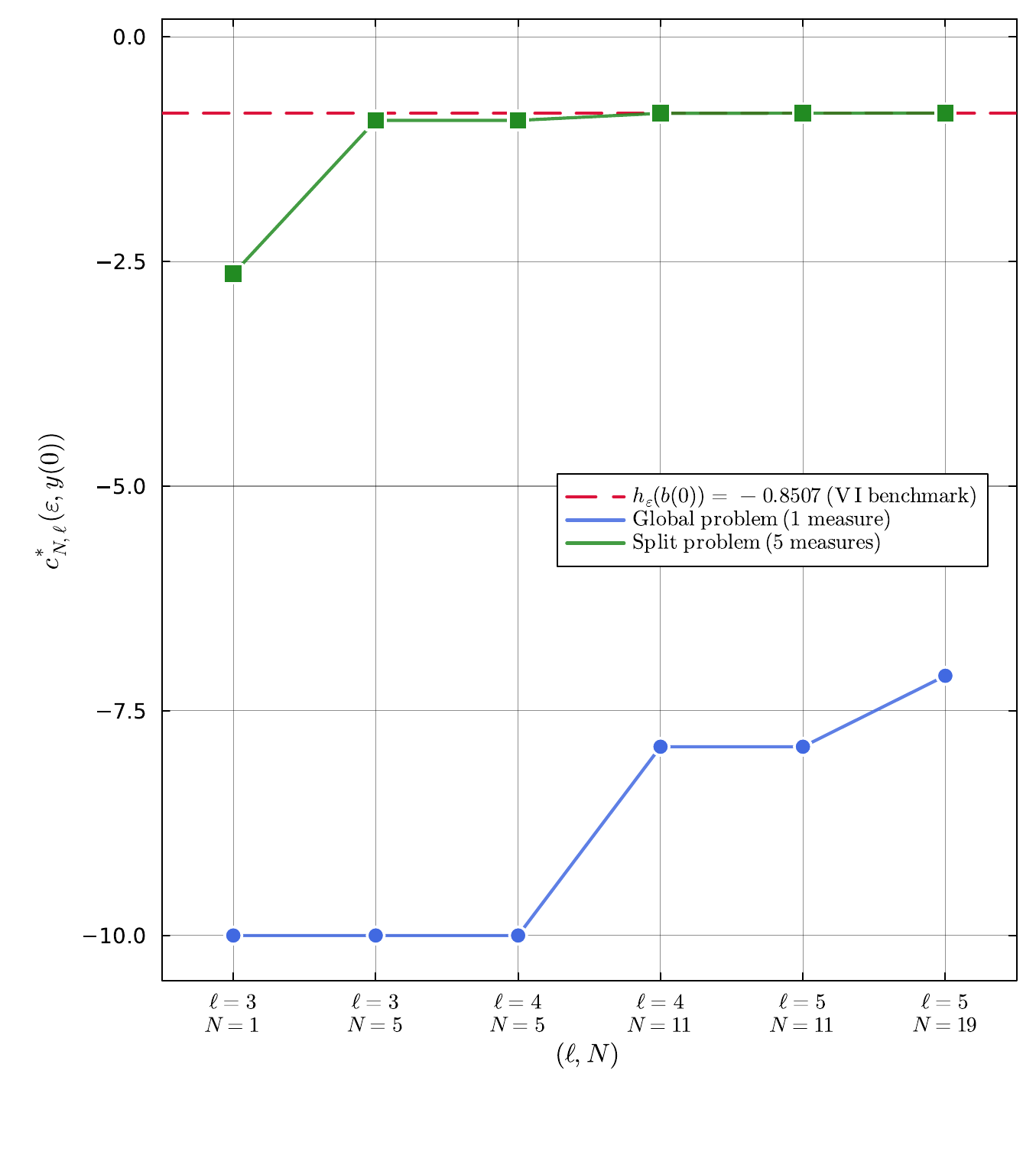}
    \end{minipage}%
    \hfill
    \begin{minipage}[c]{0.48\textwidth}
        \centering
        \includegraphics[width=\textwidth]{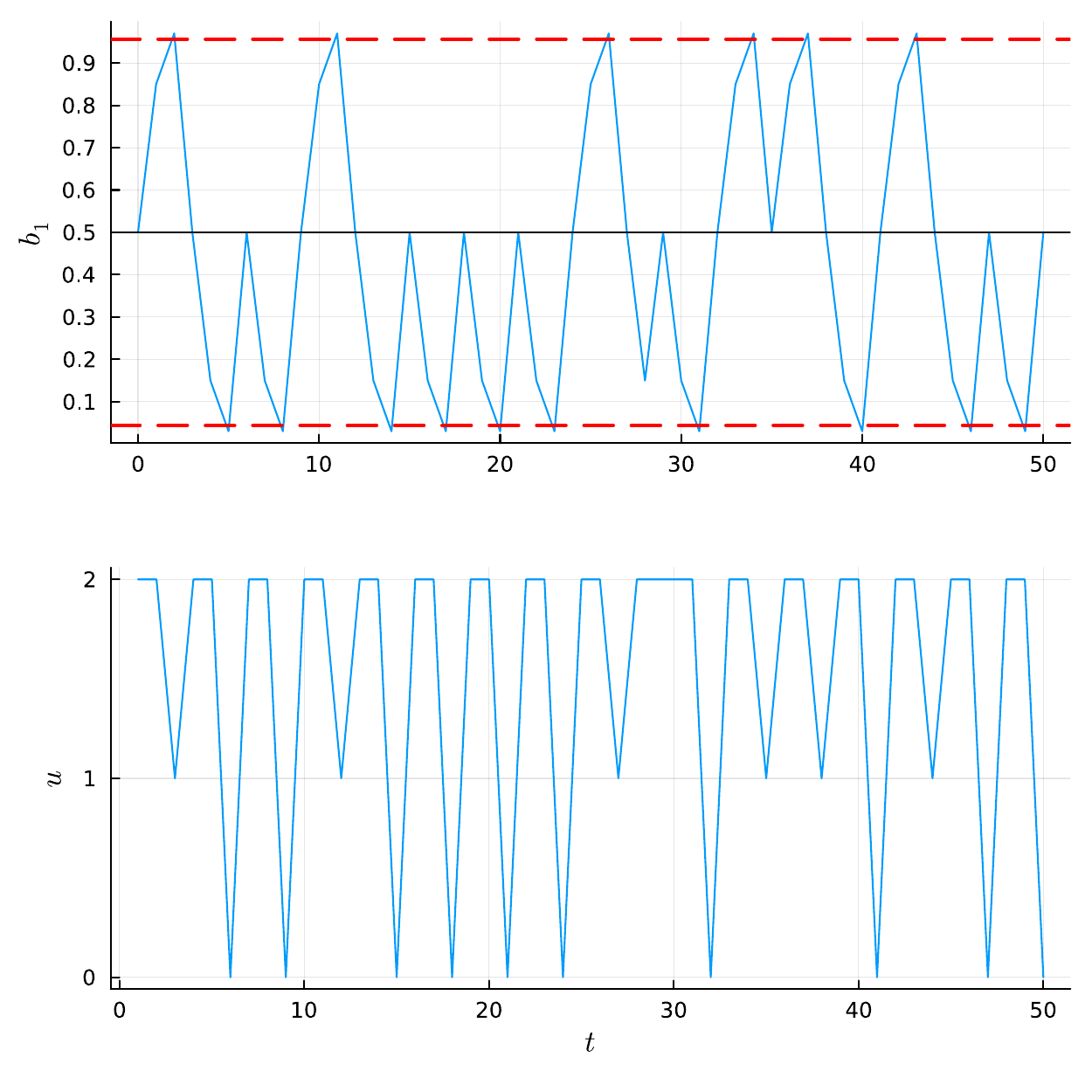}
    \end{minipage}
    
    \vspace{4pt} 
    
    \begin{minipage}{0.48\textwidth}
        \subcaption{Two-level hierarchy convergence $c_{N,\ell}^*$.}
        \label{fig:tiger_convergence}
    \end{minipage}%
    \hfill
    \begin{minipage}{0.48\textwidth}
        \subcaption{Closed-loop policy simulation.}
        \label{fig:tiger_policy}
    \end{minipage}

    \caption{The tiger problem. (a) Red dashed line: the value of $h_\epsilon(b(0)) \approx -0.8507$ obtained via value iteration. Blue line: the poor convergence of the value of the Moment-SoS problem \eqref{eq:tiger_sdp}. {\color{black} Green line: the computed values of the heuristic partitioned SDP \eqref{eq:tiger_sdp_split}.} (b) Closed-loop simulation under the policy {\color{black} $u^{19,6}(b)$ defined in \eqref{eq:uN_recursion} using the dual polynomial from \eqref{eq:tiger_sdp}}. Top: Belief $b_1(t)$. Dashed red line is the ``open-door" threshold recovered from value iteration. Bottom: Executed control $u(t) \in \{0, 1, 2\}$. The extracted policy recovers a ``listen first, open door when sufficiently confident'' behaviour.}
\end{figure}

These polynomials form the diagonal of matrix $B_s(u)$. The immediate cost 
$$c(y,u) = y_0 c_1(u) + y_1 c_2(u)$$ 
is defined by a quadratic polynomial that yields a cost of $100$ for finding the tiger, $-10$ for the prize, and $1$ for listening:
\begin{align*}
    c_1(u) &= \frac{121}{2}u^2 - \frac{341}{2}u + 100, \\
    c_2(u) &= -\frac{209}{2}u^2 + \frac{429}{2}u - 10.
\end{align*}
With this polynomial cost-dynamics pair, the problem can be formulated as a GMP \eqref{eq:gmp_problem_functional}. In line with \eqref{eq:weighted_polys}, we generate the following test functions:
\begin{equation}\label{eq:monomial_basis_tiger}
\phi_i(y) = w(y) y_0^{\alpha_{i,1}} y_1^{\alpha_{i,2}} = (y_0 + y_1) y_0^{\alpha_{i,1}} y_1^{\alpha_{i,2}}, \quad i = 1, \ldots, N_1
\end{equation}
where $\alpha(i) = (\alpha_{i,1}, \alpha_{i,2})$ enumerates multi-indices such that $|\alpha(i)| \le d$.
To aid numerical convergence, we also include unweighted monomials:
\begin{equation*}
\phi_{N_1+j}(y) = y_0^{\beta_{j,1}} y_1^{\beta_{j,2}},\quad j = 1, \ldots, N_2,
\end{equation*}
where $\beta(j) = (\beta_{j,1}, \beta_{j,2})$ enumerates the multi-indices such that $0 < |\beta(j)| \le d$. Note that since we exclude $|\beta|=0$, these functions all belong to $C_w(Y)$.  This provides a total of $N = N_1 + N_2 = 2\binom{d+2}{2} - 1$ test functions $\{\phi_k\}_{k=1}^N$. 
{\color{black} Some of these test functions are linearly dependent; the theoretical results apply to a basis of their span containing $w$.} The constraint polynomials $h_i(y,u)$ are given by
\begin{align*}
h_i(y,u) &= \phi_i(y) - (1-\e)\sum_{s \in \{0,1\}} \phi_i\left( f(y,u,s)\right).
\end{align*}
with corresponding target moments:
$$
t_i \BYDEF \e \phi_i(y(0)).  
$$
The GMP \eqref{eq:gmp_problem_functional} takes the form:
\begin{equation}\label{eq:tiger_gmp}
\begin{aligned}
\pop_{N}(\e, y(0)) \BYDEF \inf_{\lambda \in C_{w,+}(G)^*} \quad & \Big\langle \lambda, \ y_0\Big(\frac{121}{2}u^2 - \frac{341}{2}u + 100\Big)  + y_1\Big(-\frac{209}{2}u^2 + \frac{429}{2}u - 10\Big) \Big\rangle \\
\text{s.t.} \quad & \apply{\lambda}{h_i} = t_i, \quad i = 1, \dots, N
\end{aligned}
\end{equation}
with $f(y,u,s) = B_s(u)[P(u)]^T y$ (see \eqref{eq:pomdp_dyn_unnorm}) having the following components:
\begin{align*}
f_1(y,u,s) &= B_{0s}(u)\big(p_0(u)y_0 + p_1(u)y_1\big), \\
f_2(y,u,s) &= B_{1s}(u)\big(p_1(u)y_0 + p_0(u)y_1\big).
\end{align*}
We formulate the {\color{black} augmented Moment-SoS relaxation \eqref{eq:mom_problem_functional} with \eqref{eq:mom_problem_augmented}} over the semialgebraic domain:
$$
G = \{(y,u)\in\mathbb{R}^3 \mid g_j(y,u)\geq 0,\ j=1,\ldots,6,\ u(1-u)(2-u)=0\},
$$
where
$$
\{g_j\}_{j=1}^6=\{y_0(1-y_0),y_1(1-y_1),y_0,y_1,1-y_0-y_1,u(2-u)\}.
$$
To reduce the polynomial degree in $u$, we use
the following representation of the constraint
polynomials $h_i(y,u)$ on $Y\times U$:
\begin{equation*}
h_i(y,u) = \phi_i(y) - (1-\e)
\sum_{a\in U} L_a(u)
\sum_{s\in S}\phi_i(f(y,a,s)),
\end{equation*}
where $L_a(u)$ are the Lagrange interpolation
polynomials associated with $U=\{0,1,2\}$.
Setting $\e=0.1$ and $p_r=0.85$, the Moment-SoS SDP takes the form:
\begin{equation}\label{eq:tiger_sdp}
\begin{aligned}
\pop_{N,\ell}(\e,y(0)) \BYDEF \inf_{\mathbf{m}} \quad & L_{\mathbf{m}}(c) \\
\text{s.t.} \quad & L_{\mathbf{m}}(h_i)=t_i, \quad i=1,\ldots,N,\\
& L_{\mathbf{m}}(y_0+y_1)=1,\\
& M_\ell(\mathbf{m})\succeq 0,\\
& M_{\ell-d_j}(g_j\mathbf{m})\succeq 0, \quad j=1,\ldots,6,\\
& M_{\ell-\tilde d_j}(y_i g_j\mathbf{m})\succeq 0, \quad i=0,1,\quad j=1,\ldots,6,\\
& M_{\ell-2}(u(1-u)(2-u)\mathbf{m})=0,\\
& M_{\ell-2}(y_i u(1-u)(2-u)\mathbf{m})=0, \quad i=0,1.
\end{aligned}
\end{equation}
{\color{black} Solving this SDP yields a numerical dual polynomial $\psi_{N,\ell}$.} 
{\color{black} This polynomial is used to generate a closed-loop control policy via \eqref{eq:uN_recursion}.}
Starting from the indifferent belief $b(0)=y(0)=[0.5,0.5]^T$, we compute $\psi_{19,6}$ and present a simulation in \Cref{fig:tiger_policy}.
{\color{black} Under constant listening ($u=2$), the reachability argument of \eqref{eq:bandit_reachable_min} applies with $(p_0,p_1)=(p_r,1-p_r)$. Thus \Cref{as:non_empty_reachability} holds for an independent basis of the test-function span. \Cref{as:archimedean} also holds, with the control equality encoded as above.} The obtained policy listens until the belief surpasses a certainty threshold, and then opens the door perceived as safe. Evaluating this policy over $1000$ Monte Carlo
simulations of $50$ time steps yields an estimated discounted cost of $-0.8635$ with a standard error of $0.0093$, comparable to the value of $-0.8507$ obtainable by value iteration.

However, as can be seen in \Cref{fig:tiger_convergence}, the convergence of $\pop_{N,\ell}(\e,y(0))$ obtained from \eqref{eq:tiger_sdp} is poor.

We hypothesize that the slow convergence is partly due to the difficulty of approximating the piecewise-linear structure of the optimal value function using polynomial dual functions. Another contributing factor may be that the test functions here do not share the positive homogeneity property of the optimal value function (see \Cref{lem:val_equivalence}). A more detailed investigation of these issues is left for future research.

To investigate whether local polynomial approximations improve convergence, we replace \eqref{eq:tiger_sdp} with a formulation where we partition the problem over five reachability regions.

Note that, starting from the uniform initial condition $b(0)=[0.5,0.5]^T$, the Bayesian belief update \eqref{eq:pomdp_dyn} after hearing the tiger twice at the left door ($s=0$) evaluates to
\begin{equation}
b_0=\frac{p_r^2}{p_r^2+(1-p_r)^2}=\frac{\rho^2}{1+\rho^2}\approx 0.97,\quad \text{where}\quad \rho\BYDEF\frac{p_r}{1-p_r}=\frac{17}{3}.
\end{equation}
Similarly, hearing the tiger twice at the right door ($s=1$) yields $b_0=\frac{1}{1+\rho^2}\approx 0.03$.

We thus split $G$ over $K=5$ regions, $G=\bigcup_{k=1}^5 G_k$:
\begin{itemize}
    \item Outer Left region $G_{L_2}$: $b_0\leq\frac{1}{1+\rho^2}$,
    \item Inner Left region $G_{L_1}$: $\frac{1}{1+\rho^2}\leq b_0\leq 0.50$,
    \item Center region $G_C$: $y_0=y_1\iff b_0=0.50$,
    \item Inner Right region $G_{R_1}$: $0.50\leq b_0\leq\frac{\rho^2}{1+\rho^2}$,
    \item Outer Right region $G_{R_2}$: $b_0\geq\frac{\rho^2}{1+\rho^2}$.
\end{itemize}
The above inequalities are expressed in terms of the unnormalized belief variables by multiplying by $w(y)$, so that each region also contains the zero state.

For each pair of regions $j,k\in\cl K\BYDEF\{L_2,L_1,C,R_1,R_2\}$, we introduce the following transfer operator:
\begin{equation}\label{eq:transfer_def}
T_{j\to k}(\ph_i)(y,u)\BYDEF\sum_{s\in S_{j\to k}(u)}\ph_i(f(y,u,s)),
\end{equation}
where the sets $S_{j\to k}(u)$ are specified as follows. For $u\in\{0,1\}$, opening a door resets the belief to $G_C$ for all $s\in S$, that is, $S_{j\to C}(u)=S$. For listening ($u=2$), we consider the following transitions:
\begin{equation}
\begin{aligned}
s=0:\quad & L_2\to L_1,\quad L_1\to C,\quad C\to R_1,\quad R_1\to R_2,\quad R_2\to R_2,\\
s=1:\quad & L_2\to L_2,\quad L_1\to L_2,\quad C\to L_1,\quad R_1\to C,\quad R_2\to R_1.
\end{aligned}
\end{equation}
For each control $u\in U$, all other region pairs satisfy $S_{j\to k}(u)=\emptyset$. {\color{black} Domain decomposition enriches the approximation space without increasing the polynomial degree. The prescribed transitions are based on the first few iterations of the belief dynamics from $b(0)=[0.5,0.5]^T$ and need not hold throughout each region. The resulting partitioned SDP is heuristic; neither its lower-bound property nor its convergence is established here.}

To reduce the degree of the transfer polynomials in $u$, we use the Lagrange interpolation polynomials associated with the discrete control space $U=\{0,1,2\}$:
\begin{equation*}
T_{j\to k}(\phi_i)(y,u)
=
\sum_{a\in U} L_a(u)
\sum_{s\in S_{j\to k}(a)}\phi_i(f(y,a,s)),
\end{equation*}
with
$$
L_0(u)=\frac{(u-1)(u-2)}{2},\quad
L_1(u)=-u(u-2),\quad
L_2(u)=\frac{u(u-1)}{2}.
$$


Since $y(0) = [0.5, 0.5]^T \in G_C$, the initial mass enters only through the center region:
\begin{equation}
t_{i,k} \BYDEF \begin{cases}
\e \ph_i(y(0)), & k=C, \\
0, & k\neq C.
\end{cases}
\end{equation}
{\color{black} The resulting partitioned Moment-SoS approximation is}
\begin{equation}\label{eq:tiger_sdp_split}
\begin{aligned}
\tilde{\pop}_{N,\ell}(\e,y(0))
\BYDEF
\inf_{\{\mathbf m^{(k)}\}_{k\in\cl K}}
\quad&
\sum_{k\in\cl K}
L_{\mathbf m^{(k)}}\Big(
y_0\big(\tfrac{121}{2}u^2-\tfrac{341}{2}u+100\big)
+y_1\big(-\tfrac{209}{2}u^2+\tfrac{429}{2}u-10\big)
\Big)
\\
\text{s.t.}\quad&
L_{\mathbf m^{(k)}}(\ph_i)
-(1-\e)\sum_{j\in\cl K}
L_{\mathbf m^{(j)}}\big(T_{j\to k}(\ph_i)\big)
=t_{i,k},
\qquad
i=1,\ldots,N,\quad k\in\cl K,
\\
&\sum_{k\in\cl K}
L_{\mathbf m^{(k)}}(y_0+y_1)=1,
\\
&M_\ell(\mathbf m^{(k)})\succeq0,
\qquad \forall k\in\cl K,
\\
&M_{\ell-d_j}(g_j^{(k)}\mathbf m^{(k)})\succeq0,
\qquad \forall j, \quad \forall k\in\cl K,
\\
&M_{\ell-2}\big(u(1-u)(2-u)\mathbf m^{(k)}\big)=0,
\qquad \forall k\in\cl K,
\end{aligned}
\end{equation}
where $g_j^{(k)}$ are the localizing polynomials defining the region $G_k$.
{\color{black} This heuristic formulation is not covered by our convergence results and is not guaranteed to provide a lower bound on the optimal value.}

We solve \eqref{eq:tiger_sdp_split} for $\ell = 4$ and $N = 19$ and display {\color{black} the reported regional masses and the corresponding SDP value} in \Cref{tab:tiger_problem_cells}. The resulting SDP value is substantially closer to the value obtained by value iteration than the results in \Cref{fig:tiger_convergence}, {\color{black} while the reported regional masses are consistent with} the ``hear twice, open once'' strategy observed in \Cref{fig:tiger_policy}.

\begin{remark}
    The numerical results obtained for the tiger problem motivate two directions for future research:
    \begin{enumerate}
        \item A more detailed investigation of domain decomposition techniques for occupational measures (see, e.g., \cite{holtorf2022stochastic}), including the choice of regions and the construction of the corresponding transfer operators.
        \item The investigation of alternative bases of test functions, such as weighted Chebyshev or Legendre polynomials, with the aim of improving the numerical conditioning and approximation properties of the proposed relaxations.
    \end{enumerate}
\end{remark}


\begin{table}[t]
\centering
\caption{Solution of \eqref{eq:tiger_sdp_split} for $\ell = 4$, $N= 19$. {\color{black} The reported regional masses are consistent with the ``hear twice, open once" strategy.}}
\label{tab:policy}
\begin{tabular}{lcccc}
\toprule
Region & Mass & $u=0$ & $u=1$ & $u=2$ \\
\midrule
$L_2$  & 0.121 & 98.5\% & 0.0\%  & 1.5\% \\
$L_1$   & 0.180 & 1.0\%  & 0.0\%  & 99.0\% \\
$C$     & 0.399 & 0.0\%  & 0.0\%  & 100.0\% \\
$R_1$   & 0.180 & 0.0\%  & 1.0\%  & 99.0\% \\
$R_2$ & 0.121 & 0.0\%  & 98.5\% & 1.5\% \\
\midrule
\multicolumn{5}{l}{
\textbf{SDP value:} $-0.8515$,\hfill 
\textbf{VI value:} $-0.8507$
} \\
\bottomrule
\end{tabular}
\label{tab:tiger_problem_cells}
\end{table}


\section{Conclusion}
This paper establishes a connection between the Moment-Sum-of-Squares (SoS) optimization framework and Partially Observable Markov Decision Processes (POMDPs). While the rational nature of the Bayesian belief update typically obstructs direct polynomial optimization, we demonstrated that reformulating the problem over unnormalized beliefs yields strictly polynomial dynamics. To address the possible loss of contractivity of the unnormalized Bellman operator, we introduced an $\ell_1$-norm Lyapunov weight. This functional framework restores contractivity, enabling the formulation of a well-posed weighted infinite-dimensional linear program (IDLP) with strong duality guarantees.

To approximate the IDLP numerically, we proposed a two-level approximation scheme based on a semi-infinite linear program (SILP) and a generalized moment problem (GMP). Under appropriate assumptions, we established the convergence of both approximation levels, despite the lack of a uniform bound on the zeroth moment in the Moment-SoS hierarchy. We also established, under sufficient conditions, pathwise convergence of trajectories generated by feedback policies derived from the SILP relaxations. {\color{black} For the two-armed bandit problem, the extracted feedback policy agrees with the optimal myopic strategy along the simulated trajectory. For the tiger problem, despite the limited accuracy in value at the relaxation orders considered, the extracted policy recovers a threshold-type strategy.}

Future work will focus on relaxing the sufficient conditions required for the pathwise convergence of approximate trajectories (as outlined in \Cref{thm:feedback_silp}) and on establishing direct convergence guarantees for feedback policies extracted from finite-order Moment-SoS dual solutions. Furthermore, to address the combinatorial complexity of higher-degree Moment-SoS relaxations, future research will explore the integration of structural sparsity (such as chordal or term sparsity) and inner approximations (e.g., DSOS/SDSOS) to scale to higher-dimensional POMDPs. Another direction is to investigate domain decomposition techniques, as explored in the tiger example, and adapted polynomial bases to improve the numerical performance of the proposed framework.

\section*{Funding}

This research did not receive any specific grant from funding agencies in the public, commercial, or not-for-profit sectors.

\section*{Declaration of competing interest}

The authors declare that they have no known competing financial interests or personal relationships that could have appeared to influence the work reported in this paper.

\bibliographystyle{elsarticle-num}
\bibliography{references}

\appendix

\numberwithin{lemma}{section}
\numberwithin{remark}{section}
\numberwithin{proposition}{section}
\numberwithin{theorem}{section}

\section{Proofs for \Cref{sec:idlp_form}}
\subsection{Proof of \Cref{prop:strong_duality}.}
\label{app:proof_strong_duality}
Let us first demonstrate that
$\Lambda_\e(y(0))\subset W(\e,y(0))$.
Let $\pi\in\tilde{\Pi}$ and let
$\l=\l^{\pi,y(0),\e}$ be the corresponding occupational
functional. For any $\ph\in C_w(Y)$, define
$$
A_t \BYDEF (1-\e)^t
\sum_{s(1),\dots,s(t)\in S^t}\ph(y(t)).
$$
By \eqref{eq:occ_functional_def} and the definition
of $\cl L$, we have
$$
\apply{\l}{\cl L\ph}
=\e\sum_{t=0}^{\infty}(A_t-A_{t+1}).
$$
Since $\ph\in C_w(Y)$, by repeated application of
\eqref{eq:pomdp_lyapunov}, we obtain
$$
|A_t|
\leq (1-\e)^t\|\ph\|_{w,Y}
\sum_{s(1),\dots,s(t)\in S^t}w(y(t))
=(1-\e)^t\|\ph\|_{w,Y}w(y(0)).
$$
Since $0<\e<1$, we have
$\lim_{t\to\infty}A_t=0$. This implies
\begin{equation}\label{eq:any_q_2}
\apply{\l}{\cl L\ph}
=\e A_0=\e\ph(y(0)),
\end{equation}
which proves that $\l\in W(\e,y(0))$.

\medskip

Let us now prove that strong duality holds.
By \Cref{lem:T_properties}, $\tilde V_\e\in C_w(Y)$.
Moreover, as a fixed point of $\tilde{\mathcal T}$
defined in \eqref{eq:bellman_unnorm}, it satisfies
$$
\cl L\tilde V_\e\leq c.
$$
Hence, $\tilde V_\e$ is feasible for the dual problem
\eqref{eq:idlp_dual_weighted}, which implies
$$
\e\tilde V_\e(y(0))\leq\mu^*(\e,y(0)).
$$
On the other hand, for any primal feasible $\l$
and dual feasible $\psi$, we have
$$
\e\psi(y(0))
=\apply{\l}{\cl L\psi}
\leq\apply{\l}{c},
$$
where the inequality follows from the positivity
of $\l$ and dual feasibility of $\psi$.
Taking the supremum over dual feasible $\psi$ and
the infimum over primal feasible $\l$, we obtain
the weak duality relation
$$
\mu^*(\e,y(0))\leq c^*(\e,y(0)).
$$

Let $\pi^*\in\tilde{\Pi}$ be the stationary control plan
induced by the stationary optimal control plan of
\Cref{prop:fixed_pt_closed_form} via normalization.
By \Cref{lem:val_equivalence}, $\pi^*$ attains the
minimum in \eqref{eq:bellman_unnorm}.
Letting $y(t)=y^{\pi^*,y(0)}(t)$ and
$u(t)=u^{\pi^*,y(0)}(t)$, we have
$$
\tilde V_\e(y(t)) =
c(y(t),u(t))+(1-\e)\sum_{s\in S}
\tilde V_\e(f(y(t),u(t),s))
$$
for all $t\geq0$ and every observation history
$s(\cdot)$, or equivalently,
$$
c(y(t),u(t))=(\cl L\tilde V_\e)(y(t),u(t)).
$$
Therefore, by \eqref{eq:occ_functional_def},
$$
\apply{\l^{\pi^*,y(0),\e}}{c}
=\apply{\l^{\pi^*,y(0),\e}}{\cl L\tilde V_\e}
=\e\tilde V_\e(y(0)),
$$
where the last equality follows from \eqref{eq:any_q_2}.
Since $\l^{\pi^*,y(0),\e}\in W(\e,y(0))$, we have
$$
c^*(\e,y(0))
\leq\apply{\l^{\pi^*,y(0),\e}}{c}
=\e\tilde V_\e(y(0)).
$$
Combining the above inequalities, we obtain
$$
\e\tilde V_\e(y(0))
\leq\mu^*(\e,y(0))
\leq c^*(\e,y(0))
\leq\e\tilde V_\e(y(0)).
$$
This proves that
$c^*(\e,y(0))=\mu^*(\e,y(0))$.
\hfill\qed

\subsection{Proof of \Cref{thm:main_idlp}}\label{app:proofs_idlp_validity}

We prove the three parts of \Cref{thm:main_idlp}
in sequence.

\noindent \textbf{Proof of \Cref{thm:main_idlp}(i):}
Let us first demonstrate that the following inclusion holds:
\begin{equation}\label{P11}
\bar{\rm co}\Lambda_\e(y(0)) \subset W(\e,y(0))
\quad \forall \e\in(0,1).
\end{equation}
Since $W(\e,y(0))$ is convex and weak$^*$ closed,
it suffices to show that
$\Lambda_\e(y(0))\subset W(\e,y(0))$.
The latter inclusion follows from \eqref{eq:any_q_2},
established in the proof of \Cref{prop:strong_duality}.

Let us now show the converse inclusion,
$W(\e,y(0))\subseteq\bar{\rm co}\Lambda_\e(y(0))$.
By the separation theorem for convex sets, this is
equivalent to proving that for any $q\in C_w(G)$,
\begin{equation}\label{e-any-k}
\min_{\l\in\bar{\rm co}\Lambda_\e(y(0))}
\apply{\l}{q}
\leq
\min_{\l\in W(\e,y(0))}\apply{\l}{q}.
\end{equation}
Let $\tilde V_\e^q$ denote the fixed point of the
Bellman operator \eqref{eq:bellman_unnorm} with the
stage cost $c$ replaced by $q$. By the same arguments
as in \Cref{lem:T_properties}(i)--(iii),
$\tilde V_\e^q\in LS_w(Y)$.

Note that the Bellman operator preserves continuity
on $Y\setminus\{0\}$ by Berge's Maximum Theorem,
while continuity at the origin follows from the
weighted bound. Since the value iterations starting
from the zero function converge uniformly to
$\tilde V_\e^q$, we have $\tilde V_\e^q\in C_w(Y)$.

By the Bellman equation,
$$
\cl L\tilde V_\e^q\leq q.
$$
Hence, for any $\l\in W(\e,y(0))$, we have
$$
\apply{\l}{q}
\geq\apply{\l}{\cl L\tilde V_\e^q}
=\e\tilde V_\e^q(y(0)),
$$
where the last equality follows from
\eqref{eq:idlp_primal_set}.

On the other hand, let $\pi^q\in\tilde{\Pi}$ be a
stationary control plan defined by a measurable
selection of the Bellman minimizers associated
with $\tilde V_\e^q$. By the same argument as in
the proof of \Cref{prop:strong_duality}, we have
$$
\apply{\l^{\pi^q,y(0),\e}}{q}
=\apply{\l^{\pi^q,y(0),\e}}{\cl L\tilde V_\e^q}
=\e\tilde V_\e^q(y(0)).
$$
Since $\l^{\pi^q,y(0),\e}\in\Lambda_\e(y(0))$,
it follows that
$$
\min_{\l\in\bar{\rm co}\Lambda_\e(y(0))}
\apply{\l}{q}
\leq\e\tilde V_\e^q(y(0))
\leq\min_{\l\in W(\e,y(0))}\apply{\l}{q}.
$$
Since \eqref{e-any-k} holds for any $q\in C_w(G)$,
the validity of \eqref{convergence-to-W-dis}
is established.
\hfill\qed

\medskip

\noindent \textbf{Proof of \Cref{thm:main_idlp}(ii):}
\eqref{convergence-to-W-dis-3} is implied by
\eqref{convergence-to-W-dis} due to the validity
of the equalities
\begin{equation*}
\norm{y(0)}_1 h_\e(b(0))
= \min_{\l\in\Lambda_\e(y(0))}\apply{\l}{c}
= \min_{\l\in\bar{\rm co}\Lambda_\e(y(0))}
\apply{\l}{c}
\end{equation*}
(see \eqref{A3-functional} and
\eqref{eq:idlp_primal_weighted}).
\hfill\qed

\medskip

\noindent \textbf{Proof of \Cref{thm:main_idlp}(iii):}
In the proof of \Cref{prop:strong_duality}, we have
shown that $\tilde V_\e$ is feasible for the dual
problem \eqref{eq:idlp_dual_weighted} and that
$$
\e\tilde V_\e(y(0))=\mu^*(\e,y(0)).
$$
Thus, $\tilde V_\e(\cdot)$ is an optimal solution
to the dual problem.
\hfill\qed

\subsection{Proof of \Cref{thm:feedback_idlp}}
\label{app:feedback_idlp}

Let $\pi\in\tilde{\Pi}$ and let
$\l=\l^{\pi,y(0),\e}$ be the corresponding
occupational functional.
Since $\psi^*$ is feasible for the dual problem
\eqref{eq:idlp_dual_weighted}, we have
$$
c(y,u)+(1-\e)\sum_{s\in S}\psi^*(f(y,u,s))
-\psi^*(y)\geq0
\quad \forall (y,u)\in G.
$$
We define the nonnegative slack function
$$
L(y,u)\BYDEF c(y,u)-(\cl L\psi^*)(y,u).
$$
By \eqref{eq:any_q_2}, we have
$$
\apply{\l}{L}
=\apply{\l}{c}-\e\psi^*(y(0)).
$$
Since $\psi^*$ is an optimal solution to
\eqref{eq:idlp_dual_weighted}, by
\Cref{prop:strong_duality}, we obtain
$$
\e\psi^*(y(0))=\mu^*(\e,y(0))=c^*(\e,y(0)).
$$
This implies that
$$
\apply{\l}{L}=\apply{\l}{c}-c^*(\e,y(0)).
$$
Thus, by \Cref{thm:main_idlp}(ii), for $y(0)\neq0$,
the control plan $\pi$ is optimal if and only if
$\apply{\l}{L}=0$.
For $y(0)=0$, this equivalence holds trivially.

Letting $y(t)=y^{\pi,y(0)}(t)$ and
$u(t)=u^{\pi,y(0)}(t)$, we have, by
\eqref{eq:occ_functional_def},
$$
\apply{\l}{L}
=\e\sum_{t=0}^\infty(1-\e)^t
\sum_{s(1),\dots,s(t)\in S^t}L(y(t),u(t)).
$$
Since all summands are nonnegative and
$\e\in(0,1)$, the latter expression is equal to
zero if and only if
$$
L(y(t),u(t))=0
$$
for all $t\geq0$ and every observation history
$s(\cdot)$. By definition of $L$, this is precisely
the equality \eqref{eq:bellman_on_path_proof}.

Furthermore, since $L(y,u)\geq0$ for all $(y,u)\in G$,
the equality $L(y(t),u(t))=0$ implies that $u(t)$
achieves the minimum in \eqref{eq:argmin_on_path}.
\hfill\qed

\section{Proofs for \Cref{sec:silp_relaxation}}
\subsection{Proof of \Cref{lem:W_polynomial_rep}}\label{sec:W_polynomial_rep_proof}
\begin{proof}
        The inclusion $W(\e,y(0)) \subseteq W_{P}(\e,y(0))$ holds trivially. To prove the converse, let $\l \in W_{P}(\e,y(0))$. By definition, the equality
\begin{equation}\label{eq:W_polynomial_rep_1}
\apply{\l}{p(y)w(y) - (1-\e)\sum_{s \in S}p(f(y,u,s))w(f(y,u,s))} = \e p(y(0))w(y(0))
\end{equation}
holds for all $p \in P(Y)$. Define the two linear functionals $L_1, L_2 : C(Y) \to \mathbb{R}$ by
\begin{align}
L_1(z) &\BYDEF \apply{\l}{z(y)w(y)}, \label{eq:W_polynomial_rep_L1} \\
L_2(z) &\BYDEF \e z(y(0))w(y(0)) + (1-\e) \apply{\l}{\sum_{s \in S} z(f(y,u,s))w(f(y,u,s))}. \label{eq:W_polynomial_rep_L2}
\end{align}
Since $w(f(y,u,s)) \le \sum_{s \in S} w(f(y,u,s)) = w(y)$ by \eqref{eq:pomdp_lyapunov}, both $L_1(\cdot)$ and $L_2(\cdot)$ are bounded on $(C(Y), \|\cdot\|_\infty)$. By the Stone-Weierstrass theorem, they agree on all $C(Y)$. Since $\l \in C_{w,+}(G)^*$, $L_1$ is a positive linear functional. By the Riesz-Markov-Kakutani representation theorem, there exists a unique positive finite Borel measure $\mu$ on $Y$ such that 
$$\apply{\l}{z(y)w(y)} = \int_Y z \, d\mu \ \  \textnormal{for all} \ z \in C(Y).$$

We first prove that $\mu$ has no point mass at the origin, i.e., $\mu(\{0\}) = 0$. Define the continuous functions $z_k(y) \BYDEF \max(1 - k w(y), 0) \in C(Y)$ for $k > 0$. Since 
\begin{equation}\label{eq:z_k_limit_characteristic}
    \lim_{k \rightarrow \infty} z_k(y) = \begin{cases}
        1 \ \ y= 0, \\
        0 \ \ y \neq 0,
    \end{cases}
\end{equation}
the Dominated Convergence Theorem (DCT) yields:
\begin{equation}\label{eq:mu_origin_limit_1}
\lim_{k \to \infty} L_1(z_k) = \lim_{k \to \infty} \int_Y z_k \, d\mu = \mu(\{0\}).
\end{equation}
Evaluating $L_1(z_k) = L_2(z_k)$ and passing to the limit as $k \to \infty$ (noting that $\e z_k(y(0))w(y(0)) \to 0$ for any $y(0)$), we obtain:
\begin{equation}\label{eq:mu_origin_limit_2}
\mu(\{0\}) = (1-\e) \lim_{k \to \infty} \apply{\l}{\sum_{s \in S} z_k(f(y,u,s))w(f(y,u,s))}.
\end{equation}
It is readily verified that $$\max(1-kx, 0)x \le \frac{1}{4k} \ \ \textnormal{for all} \ \ x \ge 0,$$ 
since the maximum occurs at $x = \frac{1}{2k}$. Hence, 
$$\sum_{s \in S} z_k(f(y,u,s))w(f(y,u,s)) \le \frac{|S|}{4k}.$$ 
Since $z_k \le 1$, the sum is additionally bounded by $\sum_{s \in S} w(f(y,u,s)) = w(y)$ (see \eqref{eq:pomdp_lyapunov}). We can therefore bound as follows:
\begin{equation}\label{eq:mu_origin_limit_3}
\sum_{s \in S} z_k(f(y,u,s))w(f(y,u,s)) \le \min\left(w(y), \frac{|S|}{4k}\right) \BYDEF B_k(y) \in C(Y).
\end{equation}
We factor $B_k(y) = \phi_k(y)w(y)$, where $\phi_k(y) \BYDEF \min\left(1, \frac{|S|}{4k w(y)}\right)$ for $y \neq 0$ and $\phi_k(0) = 1$. The functions $\phi_k \in C(Y)$ satisfy 
\begin{equation}\label{eq:phi_k_limit_characteristic}
    \lim_{k \rightarrow \infty} \phi_k(y) = \begin{cases}
        1 \ \ y= 0, \\
        0 \ \ y \neq 0.
    \end{cases}
\end{equation}
 By \eqref{eq:mu_origin_limit_3}, the positivity of $\l$ and DCT:
\begin{equation}\label{eq:mu_origin_limit_4}
\lim_{k \to \infty} \apply{\l}{\sum_{s \in S} z_k(f(y,u,s))w(f(y,u,s))} \le \lim_{k \to \infty} \apply{\l}{\phi_k(y)w(y)} = \lim_{k \to \infty} \int_Y \phi_k \, d\mu = \mu(\{0\}).
\end{equation}
Substituting this bound into \eqref{eq:mu_origin_limit_2} yields $\mu(\{0\}) \le (1-\e)\mu(\{0\})$. Since $\e \in (0,1)$, this implies 
\begin{equation}\label{eq:mu_zero}
\mu(\{0\}) = 0.
\end{equation}
Now, take an arbitrary $\psi \in C_w(Y)$. For each integer $k \ge 1$, define the sequence
\begin{equation}\label{eq:psi_k_def}
\psi_k(y) \BYDEF \psi(y) (1 - z_k(y))
\end{equation}
and define $v_k(y)\BYDEF\psi_k(y)/w(y)$ for $y\neq0$
and $v_k(0)\BYDEF0$.
Noting that $1 - z_k(y) = \min(k w(y), 1)$, we have 
$$
|v_k(y)| = \frac{|\psi_k(y)|}{w(y)} \le |\psi(y)|\min\left(k, \frac{1}{w(y)} \right) \le  k|\psi(y)|.
$$ Since $\psi \in C_w(Y)$, $\psi$ is continuous and vanishes at the origin. Thus, $v_k$ is bounded, continuous, and also vanishes at the origin, ensuring $v_k \in C(Y)$. The identity $L_1(v_k) = L_2(v_k)$ implies
\begin{equation}\label{eq:W_limit_eq}
\apply{\l}{\psi_k(y)} = \e \psi_k(y(0)) + (1-\e)\apply{\l}{\sum_{s \in S} \psi_k(f(y,u,s))}.
\end{equation}

We now pass to the limit $k \to \infty$. First note by \eqref{eq:psi_k_def} that $\psi(y) - \psi_k(y) = \psi(y) z_k(y)$. Since $|\psi(y)| \le \|\psi\|_{w, Y} w(y)$, we have:
\begin{equation*}
|\psi(y) - \psi_k(y)| \le \|\psi\|_{w, Y} w(y)z_k(y).
\end{equation*}
By \eqref{eq:z_k_limit_characteristic} and \eqref{eq:mu_zero}, the positivity of $\l$ and DCT, we have
\begin{equation}\label{eq:limit_diff_psi}
|\apply{\l}{\psi - \psi_k}| \le \|\psi\|_{w,Y} \apply{\l}{w(y)z_k(y)} = \|\psi\|_{w,Y} \int_Y z_k d\mu \rightarrow 0 \ \ \textnormal{as} \ \ k \rightarrow \infty.
\end{equation}
Similarly, letting $\Phi(y,u) \BYDEF \sum_{s \in S} \psi(f(y,u,s))$ and $\Phi_k(y,u) \BYDEF \sum_{s \in S} \psi_k(f(y,u,s))$, we bound their difference:
\begin{equation}
|\Phi(y,u) - \Phi_k(y,u)| \le \sum_{s \in S} |\psi(f(y,u,s))| z_k(f(y,u,s)) \le \|\psi\|_{w,Y} \sum_{s \in S} w(f(y,u,s))z_k(f(y,u,s)).
\end{equation}
By \eqref{eq:mu_origin_limit_3}, this error is bounded by $\|\psi\|_{w,Y} B_k(y)$. Applying $\l$ and using \eqref{eq:phi_k_limit_characteristic} and \eqref{eq:mu_zero}:
\begin{equation}\label{eq:limit_diff_Phi}
    \begin{split}
        |\apply{\l}{\Phi(y,u) - \Phi_k(y,u)}| &\le \| \psi \|_{w, Y}  \apply{\l}{B_k(y)} \\
        &= \| \psi \|_{w, Y} \apply{\l}{\phi_k(y)w(y)} \\  
        &= \| \psi \|_{w, Y}  \int_Y \phi_k(y) d\mu \\      
        & \rightarrow 0 \ \ \textnormal{as} \ k \rightarrow \infty.
    \end{split}
\end{equation}
Thus, $\apply{\l}{\Phi_k} \to \apply{\l}{\Phi}$. 

Finally, since $1 - z_k(y(0)) \to 1$ for $w(y(0))>0$ and $\psi(0)=0$, we  obtain 
\begin{equation}\label{eq:limit_diff_psi_y0}
\lim_{k \to \infty} \e \psi_k(y(0)) = \e \psi(y(0)).
\end{equation}
Taking the limit of \eqref{eq:W_limit_eq} and applying \eqref{eq:limit_diff_psi}, \eqref{eq:limit_diff_Phi} and \eqref{eq:limit_diff_psi_y0}, we obtain
\begin{equation}
\apply{\l}{\psi(y)} = \e \psi(y(0)) + (1-\e)\apply{\l}{\sum_{s \in S} \psi(f(y,u,s))},
\end{equation}
confirming that $\l \in W(\e,y(0))$. Therefore, $W(\e,y(0)) = W_{P}(\e,y(0))$.
\end{proof}

\subsection{Support characterization and proof of \Cref{thm:feedback_silp}}\label{app:silp_convergence}
To establish trajectory convergence for the SILP relaxations, we first characterize the support of the optimal functionals. We require the following isometric identification of weighted function spaces.

\begin{lemma}\label{lem:Cw_isomorphism}
    Let $Z = \{ (y,u) \in G \mid w(y) \neq 0\} $  and $C_{b}(Z)$ be the space of bounded continuous functions on $Z$ equipped with the standard supremum norm. The space $C_w(G)$ is isometrically isomorphic to $C_b(Z)$ under the map $T:C_w(G) \rightarrow C_b(Z)$ defined by
    $$
    T(f) = f/w.
    $$
\end{lemma}
\begin{proof}
    We prove that $T$ is a well-defined isometry satisfying surjectivity.
\noindent \textit{$T$ is well-defined:} For any $f \in C_w(G)$, $T(f)$ is continuous on $Z$ since $f$ and $w$ are continuous and $w(y) \neq 0$ on $Z$. Further, by definition of $\| \cdot \|_w$, 
    $$
    \left| \frac{f(y,u)}{w(y)} \right| \le \| f \|_w < \infty,
    $$
    implying $\| T(f) \|_\infty \le \| f \|_w.$
    \\ \noindent\textit{$T$ is an isometry:} By definition,
    $$
    \| T(f) \|_\infty = \sup_{(y,u) \in Z}\left| \frac{f(y,u)}{w(y)} \right| = \| f \|_w.
    $$
    \\ \noindent \textit{$T$ is surjective:} Let $f \in C_b(Z)$. Define 
    $$
    g(y,u) = \begin{cases}
        f(y,u)w(y) \ \ \textnormal{if} \ \ w(y) \neq 0, \\
        0 \ \ \textnormal{if } w(y) = 0.
    \end{cases}
    $$
    We verify that $g \in C_w(G)$. Clearly for $w(y) \neq 0$, it is continuous. Let $(y(0), u_0)$ be such that $w(y(0)) = 0$ and $(y_n, u_n) \rightarrow (y(0), u_0)$. Since $f \in C_b(Z)$, $\exists M$ such that 
    $$\| f \|_\infty \le M \ \ \forall (y,u) \in Z.$$ Note if any $y_n$ in the sequence is such that $w(y_n) = 0$, then $g(y_n, u_n) = 0$. Otherwise, if $w(y_n) \neq 0$, then $|g(y_n, u_n)| = |f(y_n, u_n) w(y_n)| \le M w(y_n)$. Since $w(\cdot)$ is continuous, $w(y_n) \rightarrow w(y(0)) = 0$. Therefore,  $|g(y_n, u_n)| \rightarrow 0 = g(y(0), u_0)$, thus $g(y, u)$ is continuous. 

    \noindent For boundedness of $g$, note that 
     $$\norm{g}_w = \sup_{(y,u) \in G, w(y) \neq 0} \frac{|g(y,u)|}{w(y)} 
     $$
     $$
     = \sup_{(y,u) \in Z} \frac{|f(y,u)w(y)|}{w(y)} = \sup_{(y,u) \in Z} |f(y,u)| = \norm{f}_\infty. $$
    Since $f \in C_b(Z)$, $\norm{f}_\infty$ is finite. Thus, $g \in C_w(G)$.
    \noindent Finally, $T(g)(y,u) = \frac{g(y,u)}{w(y)} = \frac{f(y,u)w(y)}{w(y)} = f(y,u)$ for $(y,u) \in Z$.
    So $T(g) = f$, which proves surjectivity.
    \noindent Since $T$ is a surjective linear isometry, $C_w(G)$ and $C_b(Z)$ are isometrically isomorphic. $\ \ \Box$
\end{proof}
Let $C_c(Z)$ be the space of continuous functions with compact support on $Z$ \cite[Definition 2.9]{rudin1974real}. Clearly, $C_c(Z) \subset C_b(Z)$. 

The surjectivity section of the proof of \Cref{lem:Cw_isomorphism} demonstrates that for any $g \in C_b(Z)$, the function $f \BYDEF g \cdot w$, extended by zero where $w=0$, belongs to $C_w(G)$. Consequently, for any test function $g \in C_c(Z)$, the product $g \cdot w$ is a valid element of $C_w(G)$. 

Therefore, for any positive linear functional $\lambda \in C_{w,+}(G)^*$, we can evaluate $\lambda$ on $g \cdot w$. Because $\lambda$ is linear and positive, the mapping 
$$ g \mapsto \langle \lambda, g \cdot w \rangle $$ 
defines a positive linear functional on $C_c(Z)$. By the Riesz Representation Theorem \cite[Theorem 2.14]{rudin1974real}, there exists a unique Radon measure $\mu_\lambda$ on $Z$ such that
\begin{equation}\label{eq:mu_lambda_def}
    \int_Z g \, d\mu_\lambda = \langle \lambda, g \cdot w \rangle, \quad \forall g \in C_c(Z).
\end{equation}
We define the local support of the functional $\lambda$ restricted to the interior space $Z$.

\begin{definition}\label{def:suppZ}
    For $\lambda \in C_{w,+}(G)^*$, we define $\textup{supp}_Z(\lambda)$ as the standard topological support of its induced Radon measure $\mu_\lambda$. That is,
    $$
    \textup{supp}_Z(\lambda) \BYDEF \{z\in Z\mid \mu_\lambda(V)>0
    \text{ for every open neighborhood $V$ of $z$ in $Z$}\}.
    $$
\end{definition}

\begin{lemma}\label{lem:comp_slackness}
Let $\lambda^N \in C_{w,+}(G)^*$ be an optimal solution to the primal SILP \eqref{eq:silp_primal_N} and $\psi^N$ be an optimal solution to its dual \eqref{eq:silp_dual_N}.  
Define:
$$
S^N(y,u) \BYDEF c(y,u) + (1-\e)\sum_{s \in S}\psi^N(f(y,u,s)) - \psi^N(y).
$$
Then $S^N \ge 0$ on $G$, and $S^N(y,u) = 0$ for all $(y,u) \in \mathrm{supp}_Z(\lambda^N)$ (see \Cref{def:suppZ}).
\end{lemma}
\begin{proof}
By strong duality (\Cref{lem:strong_duality_silp}) and primal feasibility \eqref{eq:silp_con_N}, subtracting the primal constraint from the objective yields 
\begin{equation}\label{eq:slack_zero}
\langle \lambda^N , S^N \rangle = 0.
\end{equation}
Dual feasibility implies $S^N(y,u) \ge 0$ for all $(y,u) \in G$. 

Assume for contradiction that there exists a point $p \in \mathrm{supp}_Z(\lambda^N)$ such that $S^N(p) > 0$. Define the strictly positive constant $\eta \BYDEF \frac{S^N(p)}{2w(p)} > 0$. Because $S^N$ and $w$ are continuous, the ratio $S^N/w$ is continuous on $Z$. We can therefore define the open set $V \subset Z$ as:
$$
V \BYDEF \left\{ z \in Z \ \Big| \ \frac{S^N(z)}{w(z)} > \eta \right\}.
$$
By Urysohn's Lemma for locally compact Hausdorff spaces (see, e.g., \cite[Lemma 2.12]{rudin1974real}), there exists a function $f \in C_c(Z)$ such that $0 \le f \le \eta$ everywhere on $Z$, $f(p) = \eta$, and $\textup{supp}(f) \subset V$. 

We claim that $f(z) w(z) \le S^N(z)$ holds globally on $G$. We evaluate this in two regions:
\begin{itemize}
    \item For $z \in V$, $f(z) \le \eta$. By the definition of $V$, we know $\eta < S^N(z)/w(z)$. Multiplying by $w(z) > 0$ yields $f(z)w(z) \le S^N(z)$.
    \item For $z \notin V$, since $\textup{supp}(f) \subset V$, we have $f(z) = 0$. By dual feasibility, $S^N(z) \ge 0$. Thus, $f(z)w(z) = 0 \le S^N(z)$.
\end{itemize}
Thus, $S^N(z) - f(z)w(z) \ge 0$ for all $z \in G$. Since $f \in C_c(Z)$, the product $f(z)w(z)$ belongs to $C_w(G)$ (extended by $0$ outside $Z$), and its evaluation under $\lambda^N$ is given exactly by the measure $\mu_{\lambda^N}$ (see \eqref{eq:mu_lambda_def}):
$$
\langle \lambda^N, f w \rangle = \int_Z f \, d\mu_{\lambda^N}.
$$
Because $p \in \mathrm{supp}_Z(\lambda^N)$, the measure of any open neighborhood of $p$ is strictly positive. Since $f$ is continuous, non-negative, and strictly positive at $p$, its integral is strictly positive: $\int_Z f  d\mu_{\lambda^N} > 0$.

Finally, because $\lambda^N \in C_{w,+}(G)^*$ is a positive linear functional and $S^N \ge f \cdot w$, we have by monotonicity that
$$
0 < \int_Z f \, d\mu_{\lambda^N} = \langle \lambda^N, f \cdot w \rangle \le \langle \lambda^N, S^N \rangle = 0,
$$
a contradiction. Therefore, $S^N(p) = 0$ for all $p \in \mathrm{supp}_Z(\lambda^N)$.
\end{proof}

\begin{lemma}\label{lem:support_characterization}
Let $(\lambda^N,\psi^N)$ be an optimal primal-dual pair.  
Let $\mathcal Q \BYDEF \bigcup_{t=0}^\infty Q_t$ be the open neighborhood of the optimal trajectory from Assumption \ref{as:feedback_silp}(ii). Then
$$
\textup{supp}_{Z}(\lambda^N) \cap (\mathcal Q \times U)
\subseteq \{(y,u^N(y)) : y\in \mathcal Q\cap Y,\ w(y)>0\}.
$$
where $u^N(\cdot)$ is as defined in \eqref{eq:uN_recursion}.
\end{lemma}

\begin{proof}
Let $(y,u) \in \textup{supp}_{Z}(\lambda^N) \cap (\mathcal Q \times U)$. 
By \Cref{lem:comp_slackness}, $$ S^N(y,u) = 0.$$
Dual feasibility implies $S^N(y,u') \ge 0$, for all $u' \in \tilde{\cl U}(y)$. Thus,
$$\min_{u' \in \tilde{\cl U}(y)} S^N(y,u') = 0.$$
Since $u \in \tilde{\cl U}(y)$ and $S^N(y,u) = 0$, the minimum is attained at $u$:
$$
S^N(y,u) = \min_{u' \in \tilde{\cl U}(y)} S^N(y,u') = 0.
$$
By \Cref{as:feedback_silp}(ii), the minimizer is unique for $y \in \cl Q$, so $u = u^N(y)$.
\end{proof}

\begin{lemma}\label{lem:support_convergence}
Let $\{\lambda^N\}$ be a sequence of positive functionals in $C_{w,+}(G)^*$ converging in the weak-* topology to $\lambda^*$.  
Then for any $p^*\in\operatorname{supp}_Z(\lambda^*)$,
there exists a sequence $\{p_N\}$ with $p_N\in\operatorname{supp}_Z(\lambda^N)$ for all sufficiently large $N$, such that $p_N\to p^*$ in $Z$.
\end{lemma}

\begin{proof}
Let $\mu^N \BYDEF \mu_{\lambda^N}$ and $\mu^* \BYDEF \mu_{\lambda^*}$ be the induced Radon measures on $Z$. For each integer $m \ge 1$, define an open neighborhood in $Z$
$$
U_m \BYDEF B_{1/m}(p^*) \cap Z.
$$
Since $p^* \in \textup{supp}_Z(\lambda^*)$, there exists a non-negative function $g_m \in C_c(Z)$ supported in $U_m$ such that $\int_Z g_m \, d\mu^* > 0$. By the definition of the induced measures, the weak$^*$ convergence $\lambda^N \rightharpoonup \lambda^*$ implies
$$
\lim_{N \rightarrow \infty} \int_Z g_m \, d\mu^N = \int_Z g_m \, d\mu^* > 0.
$$
Since $g_m$ vanishes outside $U_m$, this ensures $\liminf_{N \to \infty} \mu^N(U_m) > 0$. So for each $m$ there exists $N_m'$ with $\mu^N(U_m) > 0$ for all $N \ge N_m'$. Define
$$
N_m \BYDEF m+\max\{N_1', \ldots, N_m'\}.
$$
to obtain an increasing sequence $N_1 < N_2 < \ldots$ with the property: for every $m$ and every $N \ge N_m$, 
$$
\mu^N(U_m) > 0.
$$
For every $N \ge N_1$, define 
$$
m(N) \BYDEF \max\{m : N_m \le N\}.
$$
Since $\mu^N(U_{m(N)}) > 0 $ we may choose
$$
p_N \in \textup{supp}_Z(\lambda^N) \cap U_{m(N)}.
$$
Hence $d(p_N, p^*) \le 1 / m(N) \rightarrow 0$, so $p_N \rightarrow p^*$.
\end{proof}

\begin{proof}[Proof of \Cref{thm:feedback_silp}]
Let $\{\lambda^N\}$ be a sequence of optimal solutions to \eqref{eq:silp_primal_N}. By \Cref{prop:N-approx-con}, $\lambda^N \rightarrow \lambda^*$, where $\l^*$ is the unique primal optimizer by \Cref{as:feedback_silp}(v). Let $\bar{\pi}$ be an optimal control plan. The associated occupational functional $\lambda^{\bar{\pi}}$ is feasible for the IDLP (by \Cref{thm:main_idlp}) and achieves the optimal value
$$
\langle \lambda^{\bar{\pi}}, c \rangle = \norm{y(0)}_1 h_\e(b(0)) = c^*(\e,y(0)),
$$
by \Cref{thm:main_idlp}. 

Fix $t \ge 0$ and let $p_t^* \BYDEF (y^{\bar{\pi}, y(0)}(t), u^{\bar{\pi}, y(0)}(t)).$  By \Cref{as:feedback_silp}(v), the optimal solution of \eqref{eq:idlp_primal_weighted} is unique, and hence $\lambda^{\bar{\pi}}=\lambda^*$. By definition of the occupational functional and
\eqref{eq:mu_lambda_def},
$$
\mu_{\lambda^*}(\{p_t^*\})
\geq \e(1-\e)^t w(y^{\bar{\pi},y(0)}(t))>0.
$$
Hence, $p_t^*\in\textup{supp}_Z(\lambda^*)$. 
By \Cref{lem:support_convergence}, there exists $p_N = (y_N, u_N) \in \textup{supp}_{Z} (\lambda^N)$ such that $p_N \rightarrow p_t^*$.

For $N$ large enough, we have $y_N\in Q_t\cap Y$, so \Cref{lem:support_characterization} implies
$$
u_N = u^N(y_N).
$$
Thus $y_N\to y^{\bar\pi}(t)$ and $u^N(y_N)=u_N\to u^{\bar\pi}(t)$. 
Using Lipschitz continuity of $u^N$,
$$
\|u^N(y^{\bar\pi}(t)) - u^{\bar\pi}(t)\|   
$$
$$
\le \|u^N(y^{\bar\pi}(t))-u^N(y_N)\| + \|u^N(y_N) - u_N\| + \|u_N-u^{\bar\pi}(t)\|
$$
$$
  \le L_u \|y^{\bar\pi}(t)-y_N\| + \|u_N-u^{\bar\pi}(t)\| \to 0.
$$
We now show by induction on $t$ that
$y^N(t)\to y^{\bar\pi}(t)$ as $N\to\infty$.
Since $y^N(0)=y^{\bar\pi}(0)=y(0)$,
the relation holds for $t=0$.
Assume that $y^N(t)\to y^{\bar\pi}(t)$ for some
$t\geq 0$. Since $Q_t$ is an open neighborhood of
$y^{\bar\pi}(t)$, we have $y^N(t)\in Q_t\cap Y$
for all sufficiently large $N$. By the Lipschitz
property of $u^N$, we have
\begin{align*}
\|u^N(y^N(t))-u^{\bar\pi}(t)\|
&\leq L_u\|y^N(t)-y^{\bar\pi}(t)\|\\
&\quad+\|u^N(y^{\bar\pi}(t))-u^{\bar\pi}(t)\|.
\end{align*}
Since both terms on the right-hand side tend to zero,
we obtain $u^N(y^N(t))\to u^{\bar\pi}(t)$.
Hence, by continuity of $f$,
$$
\begin{aligned}
y^N(t+1)
&= f(y^N(t),u^N(y^N(t)),s(t+1))\\
&\to f(y^{\bar\pi}(t),u^{\bar\pi}(t),s(t+1))\\
&= y^{\bar\pi}(t+1).
\end{aligned}
$$
Thus, the convergence of the state-control trajectories
holds for all $t\geq 0$.
\end{proof}

\section{Proofs for \Cref{sec:gmp_mom_sos}}\label{sec:proof_mom_sos_convergence}
\begin{proof}[Proof of \Cref{thm:mom_sos_convergence}.]

Let $\l$ be an optimizer of \eqref{eq:silp_primal_N} with value $c_N^*$. We first show that the value $c_N^*$ can be approximated arbitrarily closely by finite positive Borel measures satisfying the equality constraints in \eqref{eq:gmp_problem_functional}. To this end, define the convex cone
$$
K \BYDEF \operatorname{cone}\Big\{ (h_1(y,u),\ldots,h_N(y,u))^T \mid (y,u)\in G \Big\},
$$
and let $t=(t_1,\ldots,t_N)^T$. By positivity of $\l$ and the Hahn-Banach separation theorem, we have
$$
(t,c_N^*)\in \operatorname{cl}\left(
\operatorname{cone}\Big\{(h_1(y,u),\ldots,h_N(y,u),c(y,u)) \mid (y,u)\in G\Big\}
\right).
$$
Hence, there exists a sequence of finite positive atomic measures $\{\nu_k\}_{k=1}^\infty$ on $G$ such that
$$
t_i^{(k)} \BYDEF \int_G h_i(y,u)\,d\nu_k \to t_i, \quad i=1,\ldots,N,
$$
and
$$
\lim_{k\to\infty}\int_G c(y,u)\,d\nu_k=c_N^*.
$$
In particular, $t\in\operatorname{cl}(K)$. We now verify that \Cref{as:non_empty_reachability} implies that $t\in\operatorname{int}(K)$. Assume to the contrary that $t\notin\operatorname{int}(K)$. By the separation theorem for convex sets, there exists a non-zero vector $v=(v_1,\ldots,v_N)^T$ such that
$$
\sum_{i=1}^N v_i h_i(y,u)\geq 0, \quad \forall (y,u)\in G,
$$
and
$$
\sum_{i=1}^N v_i t_i=0.
$$
Defining $\psi(y)=-\sum_{i=1}^N v_i\phi_i(y)$, the above conditions can be rewritten as
$$
(1-\e)\sum_{s\in S}\psi(f(y,u,s))-\psi(y)\geq 0, \quad \forall (y,u)\in G,
$$
and
$$
\e\psi(y(0))=0.
$$
As shown in the proof of \Cref{prop:soln_existence},
these conditions imply that $\psi(y)=0$ for all
$y\in\mathcal{R}_{y(0)}$.
By \Cref{as:non_empty_reachability}, the functions
$\{\phi_i\}_{i=1}^N$ are linearly independent on
$\mathcal{R}_{y(0)}$, implying that $v=0$.
This contradicts the choice of $v$, yielding
$t\in\operatorname{int}(K)$.


Let $t^{(k)}=(t_1^{(k)},\ldots,t_N^{(k)})^T$ and choose a sequence $\delta_k\in(0,1)$ such that $\delta_k\to 0$ and $\|t-t^{(k)}\|/\delta_k\to 0$. Since
$$
\lim_{k\to\infty}\frac{t-(1-\delta_k)t^{(k)}}{\delta_k}=t
$$
and $t\in\operatorname{int}(K)$, we have
$$
t-(1-\delta_k)t^{(k)}\in K
$$
for all sufficiently large $k$. By the definition of $K$, there exists a finite positive atomic measure $\eta_k$ on $G$ such that
$$
\int_G h_i(y,u)\,d\eta_k=t_i-(1-\delta_k)t_i^{(k)}, \quad i=1,\ldots,N.
$$
Consequently, the finite positive measure
$$
\widehat{\nu}_k \BYDEF (1-\delta_k)\nu_k+\eta_k
$$
satisfies
$$
\int_G h_i(y,u)\,d\widehat{\nu}_k=t_i, \quad i=1,\ldots,N.
$$
Since $h_1=\e w$, we have
$$
\int_G w(y)\,d\eta_k=\frac{t_1-(1-\delta_k)t_1^{(k)}}{\e}\to 0.
$$
Using the fact that $c\in C_w(G)$, we obtain
$$
\left|\int_G c(y,u)\,d\eta_k\right|\leq \|c\|_w\int_G w(y)\,d\eta_k\to 0,
$$
which implies that
$$
\lim_{k\to\infty}\int_G c(y,u)\,d\widehat{\nu}_k=c_N^*.
$$
Since the truncated moment sequence of $\widehat{\nu}_k$ is feasible in {\color{black} \eqref{eq:mom_problem_functional} with \eqref{eq:mom_problem_augmented}} for any admissible relaxation order $\ell$, we have
$$
\pop_{N,\ell}(\e,y(0))\leq\int_G c(y,u)\,d\widehat{\nu}_k.
$$
Taking the limit as $k\to\infty$ yields
\begin{equation}\label{eq:limsup_ineq}
\pop_{N,\ell}(\e, y(0)) \le c_N^*(\e, y(0)) \ \ \forall \ \ell \implies \limsup_{\ell \to \infty} \pop_{N,\ell}(\e, y(0)) \le c_N^*(\e, y(0)).
\end{equation}
It remains to prove that
$$
\liminf_{\ell \to \infty} \pop_{N,\ell}(\e, y(0)) \ge c_N^*(\e, y(0)).
$$
Let $\mathbf{m}^{(\ell)}$ be any feasible moment sequence of {\color{black} \eqref{eq:mom_problem_functional} with \eqref{eq:mom_problem_augmented}}, and let $L^{(\ell)}$ denote its associated Riesz functional.

Let $\mathcal{P}_y$ be the ideal in $\mathbb{R}[y,u]$ generated by $\{y_0, \dots, y_n\}$:
$$
\mathcal{P}_y \BYDEF \Big\{ q \in \mathbb{R}[y,u] \ \Big| \ q(y,u) = \sum_{i=0}^n y_i q_i(y,u), \ \ q_i\in \mathbb{R}[y,u] \Big\}.
$$
Note that $c(y,u) \in \mathcal{P}_y$ and $h_k(y,u) \in \mathcal{P}_y$ for any $k=1,\ldots,N$, since they vanish at $y=0$. 

For any $q(y,u) = \sum_{i=0}^n y_i q_i(y,u) \in \mathcal{P}_y$, \Cref{as:archimedean}(iii) and Putinar's Positivstellensatz imply that there exists $M_q > 0$ such that $M_q \pm q_i$ belongs to the quadratic module $\mathcal{Q}(G)$ generated by the base constraints $\{g_j\}_{j=1}^J$. That is,
$$
M_q \pm q_i = \sigma_0 + \sum_{j=1}^J \sigma_j g_j
$$
for some sum-of-squares polynomials $\sigma_0$ and $\sigma_j$, depending on $i$ and the choice of sign. Multiplying by $y_i$ yields:
$$
y_i(M_q \pm q_i) = \sigma_0 y_i + \sum_{j=1}^J \sigma_j (y_i g_j).
$$
By \Cref{as:archimedean}(ii), the positivity constraints on the localizing matrices imply that, for $\ell$ sufficiently large,
$$
L^{(\ell)}(y_i(M_q \pm q_i)) \ge 0.
$$
Summing over $i=0,1,\ldots,n$:
$$
L^{(\ell)}(M_q w(y) \pm q(y,u)) \ge 0.
$$
Since $\mathbf{m}^{(\ell)}$ is feasible in {\color{black} \eqref{eq:mom_problem_functional} with \eqref{eq:mom_problem_augmented}}, we have the exact equality $L^{(\ell)}(w) = w(y(0))$. By linearity, this yields the uniform bound:
\begin{equation}\label{eq:functional_bound}
|L^{(\ell)}(q)| \le M_q w(y(0)).
\end{equation}
Since $c\in\mathcal{P}_y$, it follows from \eqref{eq:functional_bound} that
$$
\pop_{N,\ell}(\e,y(0)) \ge -M_c w(y(0))
$$
for all sufficiently large $\ell$.

Let us restrict our attention to a subsequence of relaxation degrees, still denoted by $\ell$, along which $\pop_{N,\ell}(\e,y(0))$ converges to the limit infimum.
Let $\{\mathbf{m}^{(\ell)}\}$ be a corresponding sequence of near-optimal feasible moment sequences of {\color{black} \eqref{eq:mom_problem_functional} with \eqref{eq:mom_problem_augmented}} such that the Riesz functional $L^{(\ell)}$ satisfies
$$
L^{(\ell)}(c) \le \pop_{N,\ell}(\e, y(0)) + \eta_\ell, \quad \textnormal{with} \quad \eta_\ell>0, \quad \lim_{\ell \rightarrow \infty} \eta_\ell = 0.
$$
Let $\{e_k\}_{k=1}^\infty$ be a countable monomial basis for the ideal $\mathcal{P}_y$. For each basis element $e_k$, the bound \eqref{eq:functional_bound} guarantees that the sequence of real numbers $\{L^{(\ell)}(e_k)\}_\ell$ is bounded for large $\ell$:
\begin{equation*}
    |L^{(\ell)}(e_k)| \le M_{e_k} w(y(0)).
\end{equation*}
By a standard diagonal argument, there exists a further subsequence $\{\ell_m\}$ such that the limit
\begin{equation*}
    \lim_{m \to \infty} L^{(\ell_m)}(e_k)
\end{equation*}
exists for every basis element $e_k$. Now, take any arbitrary polynomial $q \in \mathcal{P}_y$. It can be expressed as a finite combination of the basis elements:
\begin{equation*}
    q = \sum_{k=1}^K a_k e_k.
\end{equation*}
By the linearity of $L^{(\ell_m)}$, the limit for $q$ is guaranteed to exist:
\begin{equation*}
    \lim_{m \to \infty} L^{(\ell_m)}(q) = \sum_{k=1}^K a_k \left( \lim_{m \to \infty} L^{(\ell_m)}(e_k) \right).
\end{equation*}
We can therefore define the linear functional:
$$
\Lambda^*(q) \BYDEF \lim_{m \rightarrow \infty} L^{(\ell_m)}(q) \ \ \forall \ q \in \mathcal{P}_y.
$$
For each $i \in \{0, \dots, n\}$, define a corresponding linear functional on $\mathbb{R}[y,u]$ by
$$
\Lambda_i(p) \BYDEF \Lambda^*(y_i p) \ \ \forall p \in \mathbb{R}[y,u].
$$
By \Cref{as:archimedean}(iii), for any $p \in \mathbb{R}[y,u]$ such that $p(y,u) \ge 0$ on $G$, Putinar's Positivstellensatz implies $p + \delta \in \mathcal{Q}(G)$ for all $\delta > 0$. Hence, by \Cref{as:archimedean}(ii), we have $L^{(\ell_m)}(y_i(p+\delta)) \ge 0$ for all sufficiently large $m$. Passing to the limit yields:
$$
\Lambda_i(p) + \delta \Lambda^*(y_i) \ge 0.
$$
Letting $\delta \to 0$ gives $\Lambda_i(p) \ge 0$. By Haviland's theorem, each positive functional $\Lambda_i$ is represented by a finite positive Borel measure $\mu_i$ on $G$.

Let $\mu \BYDEF \sum_{i=0}^n \mu_i$. Since $\mu_i \ge 0$, we have $0 \le \mu_i \le \mu$. By the Radon-Nikodym theorem, there exist measurable functions $r_i$ such that $d\mu_i = r_i d\mu$. The bound $0 \le \mu_i \le \mu$ implies
$$
0 \le r_i \le 1, \ \ \mu\text{-a.e.},
$$
and the definition $\mu = \sum_{i=0}^n \mu_i$ implies $\sum_{i=0}^n r_i = 1$ $\mu$-a.e. Note that for any polynomial $p$,
\begin{equation*}
\int_G p y_j r_i d\mu = \int_G p y_j d\mu_i
= \Lambda^*(y_j y_i p)
= \int_G p y_i d\mu_j
= \int_G p y_i r_j d\mu.
\end{equation*}
By the Stone-Weierstrass theorem, polynomials are dense in $C(G)$, implying that $y_j r_i = y_i r_j$ $\mu$-a.e. Summing over $j$ gives
$$
w(y) r_i(y,u) = y_i \ \ \mu\text{-a.e.},
$$
which implies that $r_i(y,u) = y_i/w(y)$ $\mu$-a.e. on the set $\{w(y) > 0\}$.

Now consider an arbitrary feasible solution $v = (v_1, \dots, v_N)$ to the SILP dual \eqref{eq:silp_dual_con}, which has the slack polynomial
$$
S(y,u) \BYDEF c(y,u) - \sum_{k=1}^N v_k h_k(y,u) \ge 0 \quad \text{on } G.
$$
Because $c \in \mathcal{P}_y$ and $h_k \in \mathcal{P}_y$, we have $S \in \mathcal{P}_y$. Consequently, $S(0,u) = 0$. Since $S$ is a polynomial vanishing at $y=0$ on the compact set $G$, it follows that $S \in C_w(G)$. By the Fundamental Theorem of Calculus and the chain rule,
\begin{equation}\label{eq:ftoc_slack}
\begin{split}
S(y,u) &= S(y,u) - S(0,u) \\
&= \int_0^1 \frac{d}{dt} S(ty, u) \, dt \\
&= \sum_{i=0}^n y_i \int_0^1 \frac{\partial S}{\partial y_i}(ty,u) \, dt.
\end{split}
\end{equation}
Let $S_i(y,u) \BYDEF \int_0^1 \frac{\partial S}{\partial y_i}(ty,u) dt$, which is a polynomial.
By \Cref{as:archimedean}(i), $G = Y \times U$. Thus, for any $u \in U$ and $t \in (0,1]$, $(t\mathbf{e}_i, u) \in G$, where $\mathbf{e}_i$ is the $i$-th coordinate vector, implying $S(t\mathbf{e}_i, u) \ge 0$. Evaluating $S_i$ at $y=0$ yields:
\begin{equation}\label{eq:slack_deriv_pos}
\begin{split}
S_i(0,u) &= \int_0^1 \frac{\partial S}{\partial y_i}(0,u) \, dt \\
&= \frac{\partial S}{\partial y_i}(0,u) \\
&= \lim_{t \downarrow 0} \frac{S(t\mathbf{e}_i, u) - S(0,u)}{t} \\
&\ge 0.
\end{split}
\end{equation}
We now evaluate $\Lambda^*(S)$ using the measure $\mu$. Applying \eqref{eq:ftoc_slack}:
\begin{align*}
\Lambda^*(S)
&= \sum_{i=0}^n \Lambda^*(y_i S_i) \\
&= \sum_{i=0}^n \int_G S_i d\mu_i \\
&= \sum_{i=0}^n \int_G S_i r_i d\mu \\
&= \int_{\{w>0\}} \frac{1}{w(y)} \sum_{i=0}^n S_i(y,u) y_i \, d\mu + \int_{\{w=0\}} \sum_{i=0}^n S_i(0,u) r_i(0,u) \, d\mu \\
&= \int_{\{w>0\}} \frac{S(y,u)}{w(y)} \, d\mu + \int_{\{w=0\}} \sum_{i=0}^n S_i(0,u) r_i(0,u) \, d\mu.
\end{align*}
Note that since $S \in C_w(G)$, the integrand $S(y,u)/w(y)$ is bounded. On $\{w(y) > 0\}$, we have $S(y,u)/w(y) \ge 0$. On $\{w(y) = 0\}$, \eqref{eq:slack_deriv_pos} guarantees $S_i(0,u) \ge 0$, and $r_i \ge 0$ $\mu$-a.e. Therefore, $\Lambda^*(S) \ge 0$.

Finally, by the linearity of $\Lambda^*$ and the fact that $\Lambda^*(h_k) = \lim_{m \to\infty} L^{(\ell_m)}(h_k) = t_k$,
$$
\Lambda^*(c) - \sum_{k=1}^N v_k t_k = \Lambda^*(S) \ge 0 \implies \Lambda^*(c) \ge \sum_{k=1}^N v_k t_k.
$$
Taking the supremum over all dual feasible vectors $v$ gives $\Lambda^*(c) \ge \mu_N^*$. By the strong duality of the SILP (\Cref{lem:strong_duality_silp}), $\mu_N^* = c_N^*$. Therefore,
$$
\liminf_{\ell \to \infty} \pop_{N,\ell}(\e, y(0)) = \lim_{m \to \infty} L^{(\ell_m)}(c) = \Lambda^*(c) \ge c_N^*.
$$
Combined with the upper bound in \eqref{eq:limsup_ineq}, we conclude that $\lim_{\ell \to \infty} \pop_{N,\ell}(\e, y(0)) = c_N^*$.
\end{proof}

\end{document}